\documentclass[letterpaper,11pt,reqno]{amsart}
\usepackage[margin=3cm]{geometry}
\usepackage{amsmath,amssymb,amsfonts,amsthm}
\usepackage{graphicx,textcomp,booktabs,tabularx}
\usepackage{algorithm,algpseudocode}
\usepackage{tikz,pgfplots}
\pgfplotsset{compat=1.18}
\usepackage[normalem]{ulem}
\usepackage{subcaption}
\usepackage{xcolor,url}
\usepackage[numbers,sort&compress]{natbib}
\bibpunct[, ]{[}{]}{,}{n}{,}{,}

\usepackage{hyperref}
\hypersetup{hypertexnames=false}

\DeclareMathOperator*\argmin{argmin}

\DeclareMathOperator\diag{diag}

\theoremstyle{plain}
\newtheorem{theorem}{Theorem}
\newtheorem{proposition}[theorem]{Proposition}
\newtheorem{corollary}{Corollary}
\theoremstyle{definition}

\newtheorem{example}{Example}
\newtheorem{assumption}{Assumption}
\theoremstyle{remark}
\newtheorem{remark}{Remark}

\let\origmaketitle\maketitle
\renewcommand{\maketitle}{%
  \begingroup
  \def\uppercasenonmath##1{}%
  \let\MakeUppercase\relax
  \origmaketitle
  \endgroup
}
\begin{document}

\title[Disjunctive Cuts for Integer Polynomial Bilevel Optimization]{On Moment-SOS Disjunctive Cuts for Integer Polynomial Bilevel Optimization}

\author[V. Blanco, D. Laborda-Guti\'errez, and J. Puerto]{%
\href{https://orcid.org/0000-0002-7762-6461}{V\'ictor Blanco}$^{1}$,
\href{https://orcid.org/0009-0001-0607-3142}{Diego Laborda-Guti\'errez}$^{2}$,
and \href{https://orcid.org/0000-0003-4079-8419}{Justo Puerto}$^{2}$\\[6pt]
{\normalfont\small $^{1}$Institute of Mathematics (IMAG), Universidad de Granada}\\
{\normalfont\small $^{2}$Institute of Mathematics (IMUS), Universidad de Sevilla}\\[3pt]
{\normalfont\footnotesize\texttt{vblanco@ugr.es}, \texttt{dlaborda@us.es}, \texttt{puerto@us.es}}}
\thanks{These authors contributed equally to this work.}

\begin{abstract}
We study all-integer bilevel optimization problems with polynomial objectives and constraints, allowing the follower to be nonconvex beyond integrality and a quadratic objective. For integer-valued follower polynomials, an improving follower solution and a fixed discrete margin define an open bilevel-free region whose complement is a finite union of generally nonconvex semialgebraic branches. Rather than solving a separate nonconvex integer nonlinear cut-generating problem on every branch, we construct nested moment--sum-of-squares semidefinite outer approximations of their disjunctive hull and search for a common affine certificate in a single cut-generating semidefinite optimization problem. Under compactness and Archimedean assumptions, the hierarchy converges to the exact disjunctive hull, and any point outside that hull is separated at a finite relaxation order. Branches retaining a conic representation are instead certified by conic duality, yielding a hybrid conic--semidefinite formulation. A branch-and-cut implementation on 225 quadratically constrained instances solves 97 instances within two hours. Among the 9,655,764 cut-generating problems, 13.0\% produce a cut at order one, 53.2\% at order two, and 33.8\% certify that all branches are empty. These results demonstrate the effectiveness of low-order certificates on the tested subclass while also revealing the rapid loss of scalability as the dimension increases.
\end{abstract}

\maketitle

\section{Introduction}\label{sec:intro}

Bilevel optimization provides a natural framework for hierarchical decision-making problems in which the feasible decisions of one optimization problem depend on the optimal response of another decision maker. Such models arise in pricing, transportation, network design, energy markets, interdiction, and machine learning, among many other applications. General introductions to bilevel optimization can be found in \cite{bard2013practical,colson2007overview,dempe2020bilevel}, while bilevel models in machine learning are discussed, for instance, in \cite{bennett2008bilevel}. The hierarchical structure introduces an intrinsic source of nonconvexity, and the presence of integrality constraints further adds a substantial combinatorial component.

A generic optimistic integer bilevel problem can be formulated as
\begin{align}
\min_{x,y}\quad & f(x,y) \tag{IBP}\\
\text{s.t.}\quad & (x,y)\in\mathcal{F}^{u}, \notag\\
& x\in\mathbb{Z}^{n_1}, \notag\\
& y\in\argmin_{z}\left\{g(x,z):(x,z)\in\mathcal{F}^{l},\;z\in\mathbb{Z}^{n_2}\right\}. \notag
\end{align}
Here, $\mathcal{F}^{u}$ and $\mathcal{F}^{l}$ denote the upper- and
lower-level feasible regions.

In this paper, we focus on the class in which the objectives and the functions defining the feasible regions are multivariate polynomials. This is a rich modeling class in its own right. It also has a broad approximation scope because the Weierstrass approximation theorem and its multivariate extensions ensure that continuous functions on compact domains can be uniformly approximated to arbitrary prescribed accuracy by polynomials. Such approximations may be constructed, for example, by finite truncations of suitable polynomial bases. This density result does not turn the proposed method into an exact method for arbitrary continuous nonlinear bilevel models. Applying it beyond polynomial data requires controlling the approximation error and its effect on follower feasibility and optimality. It nevertheless makes polynomial models a potentially accurate approximation framework for continuous nonlinear data on compact domains.

In contrast to continuous bilevel optimization problems, integer bilevel problems
cannot in general be reformulated by replacing the lower-level problem
with its Karush--Kuhn--Tucker conditions. Exact methods therefore need
to enforce lower-level optimality explicitly, for instance through the
follower's value function or by directly excluding nonoptimal follower
reactions.

Early exact approaches for nonlinear mixed-integer bilevel optimization relied on enumeration, decomposition, branch-and-bound, and global optimization techniques~\citep[see][among others]{edmunds1992algorithm,jan1994nonlinear,gumucs2005global,mitsos2010global}. More recent work has developed stronger algorithmic frameworks for structured nonlinear bilevel problems. \citet{kleinert2021outer} propose outer-approximation methods for mixed-integer quadratic bilevel problems with a convex-quadratic continuous follower. The penalty branch-and-bound methods of \citet{horlander2022penalty,horlander2023penalty} likewise exploit a KKT reformulation of a continuous convex-quadratic follower and branch, or update penalties, on the resulting complementarity conditions. For a nonconvex quadratic continuous follower, \citet{bomze2025mixed} use KKT conditions only as a lower-bounding relaxation and obtain finite convergence from integer no-good and optimality cuts. These approaches can be very effective for their respective quadratic classes, but they depend on continuous-follower optimality systems and do not cover the integer polynomial follower considered here. A broader overview of mixed-integer optimization techniques in bilevel optimization is given in \citet{kleinert2021survey}.

A complementary line of research separates bilevel-infeasible solutions directly. \emph{Disjunctive cuts} were already used for continuous linear bilevel optimization by \citet{audet2007disjunctive}, who derive a disjunctive reformulation from linear optimization duality. The bilevel-free-set methodology of \citet{fischettiUseIntersectionCuts2018} provides the key construction for mixed-integer bilevel linear optimization: an improving follower solution induces a bilevel-free region whose complement admits a finite polyhedral disjunction, allowing intersection and disjunctive cuts to be generated. \citet{gaarSOCPbasedDisjunctiveCuts2024} extend this principle to all-integer problems with second-order-cone upper-level constraints, a convex quadratic follower objective, and linear follower constraints. Their cut-generating problems are SOCPs. \citet{horlander2025using} address jointly convex integer nonlinear bilevel optimization. Their disjunctive cut-generating problem is itself a generally nonconvex integer nonlinear optimization problem, which they decompose into smaller branchwise problems that can be solved in parallel and are convex only under additional conditions. Most recently, \citet{taninmis2026nonconvex} consider all-integer models with linear constraints and leader objective, and a nonconvex quadratic follower objective. They obtain linear cut-generating optimization problems from improving-direction bilevel-free sets and develop tailored direction-generation and redundancy strategies.

Table~\ref{tab:bilevel-disjunctive-literature} summarizes the recent progression of disjunctive-cut methodology for bilevel optimization and highlights the gap addressed in this paper.

\begin{table}[t]
\caption{Compact comparison of disjunctive-cut methods for bilevel optimization.}
\label{tab:bilevel-disjunctive-literature}
\centering
\small
\setlength{\tabcolsep}{4pt}
\renewcommand{\arraystretch}{1.12}
\begin{tabularx}{\textwidth}{@{}>{\raggedright\arraybackslash}p{0.31\textwidth}>{\raggedright\arraybackslash}X>{\raggedright\arraybackslash}p{0.20\textwidth}@{}}
\toprule
\textbf{Bilevel problem class} & \textbf{Disjunctive-cut methodology} & \textbf{Reference} \\
\midrule
Continuous linear & Complementarity disjunction from linear duality and disjunctive cuts & \citep{audet2007disjunctive} \\
Mixed-integer linear & Improving-solution bilevel-free sets, intersection cuts, and disjunctive cuts & \citep{fischettiUseIntersectionCuts2018} \\
All-integer, conic upper level, convex-quadratic follower objective, and linear follower constraints & Bilevel-free disjunctions and SOCP cut-generating optimization problems & \citep{gaarSOCPbasedDisjunctiveCuts2024} \\
All-integer, jointly convex objectives and constraints & Branchwise integer nonlinear cut generation, with convexity under additional sufficient conditions & \citep{horlander2025using} \\
All-integer, linear constraints and leader objective, and nonconvex-quadratic follower objective & Improving-direction bilevel-free sets and linear cut-generating optimization problems & \citep{taninmis2026nonconvex} \\
\midrule
\textbf{All-integer, multivariate polynomial objectives and constraints with convex feasible region} & \textbf{Semialgebraic bilevel-free disjunctions, adaptive moment--SOS separation, finite-order certificates, and exact conic certificates for representable branches} & \textbf{This paper} \\
\bottomrule
\end{tabularx}
\end{table}

Our scope and mechanism differ from each of these contributions. We allow polynomial objectives and constraints at both levels and integer variables for both decision makers. Thus, the follower may be nonconvex because of general polynomial structure, rather than only because of integrality or an indefinite quadratic objective. The induced branches are semialgebraic and usually lack exact tractable convex descriptions. We do not solve one nonconvex integer optimization problem per branch. Instead, moment--SOS relaxations convexify the branches, and their certificates for a common affine inequality are combined in a single cut-generating SDP. Section~\ref{sec:moments} establishes finite-order separation whenever the candidate lies outside the exact disjunctive hull. Exact conic certificates replace SOS certificates only for those individual branches that retain a conic representation.

These developments show that bilevel-free cuts can be extended well beyond the linear setting, but they also reveal a central computational difficulty: even when the underlying bilevel problem is convex, the complement of a nonlinear lower-level constraint is generally nonconvex, and the induced disjunctive branches need not admit a tractable convex description. Consequently, generating a cut may itself require solving nonconvex integer nonlinear optimization problems. This motivates a complementary strategy in which the nonconvex branches are first convexified, exactly when possible and otherwise through systematically improvable convex outer approximations.

This perspective connects nonlinear bilevel optimization with the broader literature on disjunctive convexification. \citet{judice2006complementarity} incorporate disjunctive cuts in a branch-and-bound method to strengthen lower bounds for optimization problems with complementarity constraints, including reformulated bilevel instances. For reverse-convex sets, \citet{towle2020intersection} construct two-term and multi-term intersection disjunctions that can feed a cut-generating linear optimization problem. In mixed-integer conic optimization, \citet{lodi2023disjunctive} derive conic cut-generating optimization problems, analyze normalization and conic-infeasible separation, and develop conic lifting and strengthening. \citet{fang2026disjunctive} use a disjunctive oracle to generate convex-hull inequalities that strengthen Benders reformulations of mixed-integer linear optimization problems. Unlike these general-purpose convexification settings, our union is generated dynamically by an improving follower solution, and it changes with the candidate and the current relaxation.

Nonlinear intersection-cut methods provide complementary tools for structured nonconvex regions. In particular, \citet{modaresiIntersectionCutsNonlinear2016} develop convexification techniques for broad classes of nonlinear sets, while \citet{burerHowConvexifyIntersection2017} derive exact and second-order-cone-representable convexifications for relevant quadratic sets. Their use here is complicated by the fact that the disjunction is generated dynamically from improving follower solutions and changes as node restrictions and previously generated cuts modify the current relaxation.

In this paper, we develop a convexification-based framework for bilevel-free disjunctive cuts in integer polynomial bilevel optimization. Given a bilevel-infeasible point and an improving follower solution, lower-level optimality induces a finite disjunction whose branches describe the complement of a suitable bilevel-free region within the current relaxation. In contrast to approaches that optimize directly over these generally nonconvex branches, our framework constructs convex outer approximations and derives separating inequalities through semidefinite or conic duality.

Our first contribution concerns the construction of the bilevel-free region. For polynomial bilevel problems whose data can be scaled so that the relevant functions are integer-valued on the integer lattice, integrality provides a fixed discrete separation margin. The same half-unit margin makes the improvement and feasibility inequalities strict at the candidate point. The complement of the resulting strict-inequality region is a finite union of closed semialgebraic branches.

Our second contribution is a convexification framework for the resulting nonlinear disjunctive branches. We represent each branch as a basic closed semialgebraic set and construct a hierarchy of semidefinite outer approximations based on moment and sum-of-squares techniques. Increasing the relaxation order yields nested and progressively stronger approximations of the corresponding convex hulls. The cut-generating method of \citet{horlander2025using} decomposes a nonconvex problem into branchwise subproblems. We instead combine branchwise SOS certificates for a common affine inequality in one SDP at each relaxation order.

Our third contribution concerns finite-order separation and its use within a cutting-plane framework. We show that, whenever a bilevel-infeasible extreme point of the current compact convex relaxation admits an improving follower solution, the discrete-margin construction places the point in the interior of the associated bilevel-free set and therefore outside the corresponding disjunctive hull. Under an Archimedean assumption, a strong separating affine inequality admits finite-degree SOS certificates on all branches. Hence, some finite level of the moment hierarchy generates a valid linear cut separating the current point.

Our fourth contribution identifies how the construction simplifies when the lower-level model has conic-representable structure. Any disjunctive branch that remains conic representable can be handled exactly by a conic Farkas certificate, avoiding moment matrices for that branch. We state the resulting hybrid conic--SOS cut-generating problem and clarify an important limitation: the complement of a general nonlinear cone is not convex, so the shortcut applies only to branches that themselves admit a conic representation (in particular, to the affine half-space branches arising from scalar linear follower constraints), not automatically to every conic follower constraint.

The resulting approach connects bilevel-free sets, nonlinear disjunctive convexification, and moment--sum-of-squares relaxations within a unified cut-generation framework. The relaxation order provides a natural trade-off between computational effort and cut strength, suggesting adaptive strategies in which higher-order relaxations are invoked only when lower-order approximations fail to separate a bilevel-infeasible point.

The remainder of the paper is organized as follows. Section~\ref{sec:problem} introduces the problem class and the necessary preliminaries. Section~\ref{sec:bilevelfree} develops the bilevel-free construction and the associated nonlinear disjunctions. Section~\ref{sec:moments} derives moment--sum-of-squares outer approximations of the branches, formulates the semidefinite cut-generating problem, and establishes finite-order separation and an adaptive relaxation-order strategy. Subsection~\ref{sec:conic} gives the conic simplification and hybrid conic--SOS formulation. Subsection~\ref{sec:algorithm} embeds the cuts in a branch-and-cut method. Section~\ref{sec:computational} presents the computational study, and Section~\ref{sec:conclusions} concludes the paper.

\section{Preliminaries}\label{sec:problem}

We define the problem class and its high-point relaxation, and introduce the notation used for bilevel-free sets, moments, and sums of squares.

We consider the optimistic integer bilevel problem
\begin{align}
\min_{x,y}\quad & f(x,y) \label{eq:ibp}\\
\text{s.t.}\quad
& p_i(x,y)\geq 0, && i\in I, \notag\\
& y\in\Omega(x), \notag\\
& x\in\mathbb Z^{n_1}, \notag
\end{align}
where
\begin{equation}\label{eq:follower}
\Omega(x):=
\argmin_{z\in\mathbb Z^{n_2}}
\left\{
g(x,z):
p_j(x,z)\geq 0,\ j\in J
\right\}.
\end{equation}
Here, $x\in\mathbb Z^{n_1}$ and $y\in\mathbb Z^{n_2}$ are the upper- and lower-level variables, respectively, and $f$, $g$, and $p_k$, $k\in I\cup J$, are polynomial functions. We assume throughout that the relevant feasible regions are bounded and that the follower problem is feasible for every upper-level solution under consideration.

For fixed $x$, let
\begin{equation}
F(x):=
\left\{
z\in\mathbb Z^{n_2}:
p_j(x,z)\geq0,\ j\in J
\right\},
\qquad
\Phi(x):=\min_{z\in F(x)}g(x,z).
\end{equation}
Hence,
\begin{equation}
\Omega(x)=
\left\{
y\in F(x):
g(x,y)=\Phi(x)
\right\}.
\end{equation}
A point $(x,y)$ satisfying the upper-level constraints and $y\in\Omega(x)$ is called \emph{bilevel feasible}.

Removing lower-level optimality yields the \emph{high-point relaxation} (HPR)
\begin{align}
\min_{x,y}\quad & f(x,y) \label{eq:hpr}\\
\text{s.t.}\quad
& p_k(x,y)\geq0, && k\in I\cup J, \notag\\
& x\in\mathbb Z^{n_1},\quad y\in\mathbb Z^{n_2}. \notag
\end{align}
Its integer feasible region and its continuous relaxation are denoted by
\begin{align}
\mathcal H
&:=
\left\{
(x,y)\in\mathbb Z^{n_1+n_2}:
p_k(x,y)\geq0,\ k\in I\cup J
\right\}, \\
\mathcal P^0
&:=
\left\{
(x,y)\in\mathbb R^{n_1+n_2}:
p_k(x,y)\geq0,\ k\in I\cup J
\right\}.
\end{align}

For $(x^*,y^*)\in\mathcal H$, a point $\hat y\in F(x^*)$ satisfying
\begin{equation}\label{eq:improving-follower}
g(x^*,\hat y)<g(x^*,y^*)
\end{equation}
is called an \emph{improving follower solution}. Such a point certifies that $(x^*,y^*)$ is not bilevel feasible.

Given a set $\mathcal P\subseteq\mathbb R^{n_1+n_2}$, a set
$S\subseteq\mathbb R^{n_1+n_2}$ is called \emph{bilevel-free} with respect to $\mathcal P$ if
\begin{equation}\label{eq:bilevel-free}
\operatorname{int}(S)\cap\mathcal B(\mathcal P)=\emptyset,
\end{equation}
where $\mathcal B(\mathcal P)$ denotes the bilevel-feasible points contained in $\mathcal P$. We use $\operatorname{conv}(S)$ and $\operatorname{clconv}(S)$ to denote the convex hull and closed convex hull of a set $S$, respectively.
We distinguish this standard interior-free notion from the stronger property that $S$ itself contains no bilevel-feasible integer point. In the construction below, $S^+(\hat y)$ has the stronger property, while $S^\circ(\hat y):=\operatorname{int}S^+(\hat y)$ is the open bilevel-free region whose complement generates the disjunction.

We also assume that the leader objective $f$ and the feasible region $\mathcal P^0$ are convex. In addition, if the coefficients of $f$ are rational, one can also assume $f$ is linear through the introduction of auxiliary integer variables. The feasible region $\mathcal P^0$ is convex when all polynomials $p_k, \; k \in I \cup J$ are concave. However, requiring only $\mathcal P^0$ to be convex encompasses a broader class of optimization problems that include SOCP and SDP problems, since the convex conic constraints of these problems decompose into multiple polynomial constraints that can be neither concave nor convex.

Unlike the upper-level objective, no convexity conditions are asked of the follower objective function $g$. However, we do assume the existence of an oracle that, given a value $x^*$ of the upper-variables, returns an optimal solution $\hat y \in \Omega(x^*)$ of the follower problem with $x=x^*$, that is, that follower problems can be solved to optimality. This condition could be relaxed by requiring only an oracle that returns an improving follower solution $\hat y \in F(x^*)$ of a given $(x^*,y^*)$.

\subsection{Moment and sum-of-squares notation}

We briefly recall the moment and sum-of-squares notation used throughout the paper~\citep[see, e.g.][]{lasserre2001global}. For $w\in\mathbb R^n$, let $\mathbb N_d^n:=\{\alpha\in\mathbb N^n:|\alpha|\leq d\}$, write $w^\alpha:=\prod_{i=1}^n w_i^{\alpha_i}$, and denote by $v_d(w):=(w^\alpha)_{\alpha\in\mathbb N_d^n}$ the vector of monomials of degree at most $d$.

Consider the basic closed semialgebraic set
\begin{equation}\label{eq:basic-semialgebraic}
K:=\{w\in\mathbb R^n:q_j(w)\geq0,\ j=1,\ldots,m\}.
\end{equation}
For a truncated moment sequence $z=(z_\alpha)_{\alpha\in\mathbb N_{2r}^n}$, let $L_z(q):=\sum_\alpha q_\alpha z_\alpha$ denote the Riesz functional. The moment matrix is $M_r(z):=L_z(v_rv_r^\top)$ and, for a polynomial $q$ with $r_q:=\lceil\deg(q)/2\rceil$, its localizing matrix is
$$
M_{r-r_q}(qz):=L_z\bigl(qv_{r-r_q}v_{r-r_q}^\top\bigr).
$$
The order-$r$ moment relaxation of $K$ is
\begin{equation}\label{eq:moment-relaxation}
\mathcal M_r(K):=
\left\{z \in \mathbb R^{\mathbb N^n_{2r}} :z_{\boldsymbol 0}=1,\ M_r(z)\succeq0,\ M_{r-r_j}(q_jz)\succeq0,\ j=1,\ldots,m\right\},
\end{equation}
where $r_j:=\lceil\deg(q_j)/2\rceil$. Its projection onto the first-order moments is
\begin{equation}\label{eq:projected-moment-relaxation}
K_r:=\{w\in\mathbb R^n:\exists z\in\mathcal M_r(K),\ z_{e_i}=w_i,\ i=1,\ldots,n\}.
\end{equation}
The moment hierarchy yields the nested outer approximations
\begin{equation}\label{eq:moment-hierarchy}
\operatorname{conv}(K)\subseteq K_{r+1}\subseteq K_r,
\end{equation}
where the second inclusion follows from the truncation of any feasible order-$(r+1)$ moment sequence to order $r$~\citep[see][]{lasserre2001global}.

A polynomial $\sigma$ is a \emph{sum of squares} (SOS) if $\sigma=\sum_\ell h_\ell^2$ for some polynomials $h_\ell$. The quadratic module generated by $q=(q_1,\ldots,q_m)$ is
\begin{equation}\label{eq:quadratic-module}
Q(q):=\left\{\sigma_0+\sum_{j=1}^m\sigma_jq_j:\sigma_j\ \text{SOS},\ j=0,\ldots,m\right\},
\end{equation}
and $Q_r(q)$ denotes its truncation to degree at most $2r$. If $Q(q)$ is Archimedean, Putinar's Positivstellensatz implies that every polynomial strictly positive on $K$ belongs to $Q(q)$ \citep{putinar1993positive}. Together with the moment representation underlying the Lasserre hierarchy, this yields, for $r_{\min}:=\max_j r_j$,
\begin{equation}\label{eq:moment-convergence}
\bigcap_{r\geq r_{\min}}K_r=\operatorname{clconv}(K).
\end{equation}
\citep[see][]{lasserre2001global,putinar1993positive}. Thus, $h\in Q_r(q)$ provides an order-$r$ SOS certificate of $h\geq0$ on $K$. For bounded $K$, the Archimedean property can be enforced by adding a redundant constraint $R^2-\|w\|_2^2\geq0$ for sufficiently large $R$.

\section{Bilevel-free sets and disjunctions}
\label{sec:bilevelfree}

We show how an improving follower solution defines a bilevel-free region and a disjunction that contains all bilevel-feasible points. The construction uses the following integrality assumption.

\begin{assumption}\label{ass:integer-valued}
The polynomials $g$ and $p_j$, $j\in J$, are integer-valued on the integer
lattice, i.e.,
$$
g(x,y)\in\mathbb Z,
\qquad
p_j(x,y)\in\mathbb Z,\quad j\in J,
$$
for every $(x,y)\in\mathbb Z^{n_1+n_2}$.
\end{assumption}

Assumption~\ref{ass:integer-valued} is satisfied, after a positive scaling,
whenever the corresponding polynomials have rational coefficients.
Indeed, multiplying each constraint by a positive common denominator does
not modify its feasible set, while a positive scaling of the follower
objective does not modify its minimizers. We therefore use the same notation
for the scaled polynomials.

Let $(x^*,y^*)\in\mathcal H$ be bilevel infeasible and let
$\hat y\in F(x^*)$ be an improving follower solution. Associated with
$\hat y$, define
\begin{equation}\label{eq:extended-bilevel-free}
S^+(\hat y):=
\left\{
(x,y)\in\mathbb R^{n_1+n_2}:
\begin{array}{l}
g(x,y)-g(x,\hat y)\geq \frac12,\\[1mm]
p_j(x,\hat y)\geq -\frac12,\quad j\in J
\end{array}
\right\}.
\end{equation}
Integrality justifies the fixed margin $1/2$.

\begin{proposition}\label{prop:bilevel-free}
Under Assumption~\ref{ass:integer-valued}, the set $S^+(\hat y)$ contains
no bilevel-feasible integer point. Moreover, if $\hat y$ is an improving
follower solution for $(x^*,y^*)$, then
$$
(x^*,y^*)\in\operatorname{int} S^+(\hat y).
$$
\end{proposition}

\begin{proof}
Let $(x,y)\in S^+(\hat y)\cap\mathbb Z^{n_1+n_2}$. Since
$g(x,y)-g(x,\hat y)$ is integer-valued,
$$
g(x,y)-g(x,\hat y)\geq\frac12
\quad\Longrightarrow\quad
g(x,\hat y)<g(x,y).
$$
Likewise, $p_j(x,\hat y)\in\mathbb Z$ and
$p_j(x,\hat y)\geq-1/2$ imply
$p_j(x,\hat y)\geq0$ for every $j\in J$. Hence,
$\hat y\in F(x)$ and strictly improves $y$ in the follower problem, so
$(x,y)$ cannot be bilevel feasible.

Now let $\hat y$ improve $(x^*,y^*)$. Since both objective values are
integer,
$$
g(x^*,y^*)-g(x^*,\hat y)\geq1.
$$
Moreover, $\hat y\in F(x^*)$ implies
$p_j(x^*,\hat y)\geq0$ for all $j\in J$. Thus all inequalities defining
$S^+(\hat y)$ hold strictly at $(x^*,y^*)$, proving the second claim.
\end{proof}

Let $S^\circ(\hat y):=\operatorname{int}S^+(\hat y)$, equivalently the region obtained by imposing all defining inequalities of $S^+(\hat y)$ strictly. Its complement admits the finite disjunction
\begin{equation}\label{eq:bilevel-disjunction}
D_0(\hat y)\ \vee\ \bigvee_{j\in J}D_j(\hat y),
\end{equation}
where
\begin{align}
D_0(\hat y)
&:=
\left\{
(x,y):
g(x,y)-g(x,\hat y)\leq\frac12
\right\},
\label{eq:branch0}\\
D_j(\hat y)
&:=
\left\{
(x,y):
p_j(x,\hat y)\leq-\frac12
\right\},
\qquad j\in J.
\label{eq:branchj}
\end{align}
By Proposition~\ref{prop:bilevel-free} and its proof, the candidate lies in the open region $S^\circ(\hat y)$, while every bilevel-feasible integer point lies outside the closed set $S^+(\hat y)$ and hence outside $S^\circ(\hat y)$.

Let $\mathcal P\subseteq\mathcal P^0$ be a continuous relaxation containing
the bilevel-feasible points under consideration. Define
\begin{equation}\label{eq:branch-sets}
\mathcal P_0(\hat y):=
\mathcal P\cap D_0(\hat y),
\qquad
\mathcal P_j(\hat y):=
\mathcal P\cap D_j(\hat y),
\quad j\in J.
\end{equation}
Proposition~\ref{prop:bilevel-free} implies that every bilevel-feasible
integer point in $\mathcal P$ belongs to
\begin{equation}\label{eq:disjunctive-union}
\mathcal P_0(\hat y)
\cup
\bigcup_{j\in J}\mathcal P_j(\hat y).
\end{equation}

Consequently, every inequality valid for
\begin{equation}\label{eq:disjunctive-hull}
\mathcal C(\hat y,\mathcal P)
:=
\operatorname{clconv}
\left(
\mathcal P_0(\hat y)
\cup
\bigcup_{j\in J}\mathcal P_j(\hat y)
\right)
\end{equation}
is valid for all bilevel-feasible points in $\mathcal P$.

The following result identifies an important case in which the current
bilevel-infeasible point lies outside the disjunctive hull.

\begin{proposition}\label{prop:extreme-separation}
Let $\mathcal P$ be compact and convex, let
$w^*:=(x^*,y^*)\in\mathcal H\cap\mathcal P$ be an extreme point of
$\mathcal P$, and let $\hat y$ be an improving follower solution for
$w^*$. Then
$$
w^*\notin\mathcal C(\hat y,\mathcal P).
$$
\end{proposition}

\begin{proof}
All defining inequalities of $S^+(\hat y)$ hold strictly at $w^*$ by the proof of Proposition~\ref{prop:bilevel-free}. Hence,
$$
w^*\notin
\mathcal P_0(\hat y)\cup\bigcup_{j\in J}\mathcal P_j(\hat y).
$$
Suppose, by contradiction, that $w^*$ belongs to the convex hull of this
union. Then $w^*$ can be expressed as a convex combination of points of
$\mathcal P$. Since $w^*$ does not belong to the union, this is a
nontrivial convex combination of points distinct from $w^*$,
contradicting the extremality of $w^*$ in $\mathcal P$.

Moreover, each $\mathcal P_k(\hat y)$ is closed and contained in the
compact set $\mathcal P$. Hence, their finite union is compact and its
convex hull is compact, and therefore closed. Consequently,
$$
w^*\notin\mathcal C(\hat y,\mathcal P).
$$
\end{proof}
If $\mathcal P$ is basic closed semialgebraic, then so are the sets in \eqref{eq:branch-sets}.
Even when $\mathcal P$ is convex, the branches
$\mathcal P_j(\hat y)$ need not be convex, since
$p_j(x,\hat y)\leq-1/2$ reverses the inequality defining the corresponding
lower-level constraint. Hence, the relevant object for disjunctive
separation is the convex hull in \eqref{eq:disjunctive-hull}.

\begin{remark}
    Integrality of the variables involved in the follower problem is necessary in order for Proposition~\ref{prop:bilevel-free} to hold. That is, this result holds under the assumption that all follower variables are integer and that all leader variables involved in the follower problem are integer. In a mixed-integer generalization, non-coupling upper-level variables would be allowed to be continuous and the proposition would still be satisfied.
\end{remark}

\begin{example}\label{ex:bilevel-free-geometry}
Consider the quadratic integer bilevel problem
\begin{align*}
    \min\quad & 2x+y\\
    \text{s.t.}\quad
    & x\geq y^2, \\
    & y \leq 0, \\
    & y\in\argmin_{z \in\mathbb Z}
    \left\{
        z:
        x^2+z^2\leq25
    \right\},\\
    & x\in\mathbb Z.
\end{align*}

Here, $x$ is the leader variable and $y$ is the follower variable. Its high-point relaxation is obtained by replacing follower optimality with follower feasibility, namely
\begin{align*}
    \min\quad & 2x+y\\
    \text{s.t.}\quad
    & x\geq y^2, \\
    & y \leq 0, \\
    & x^2 + y^2 \leq 25, \\
    & x, y \in\mathbb Z.
\end{align*}
Let $\mathcal P$ denote the feasible region of its continuous relaxation. Given a feasible solution $(x^*, y^*) \in \mathcal P \cap \mathbb Z^2$ and an improving follower solution $\hat y \in \mathbb Z$, the construction in
\eqref{eq:extended-bilevel-free} gives
$$
S^+(\hat y)
=
\left\{
(x,y):
y-\hat y\geq\frac12,\quad
x^2+\hat y^2\leq25+\frac12
\right\},
$$
and hence the disjunction
$$
y-\hat y\leq\frac12
\quad\vee\quad
x^2+\hat y^2\geq25+\frac12.
$$

The first branch $\mathcal P_0(\hat y)$ is the portion of $\mathcal P$ below the line $y = \hat y + 1/2$, while the second $\mathcal P_1(\hat y)$ is the portion outside the region described by $x^2 \geq 25 + \frac12 - \hat y^2$.

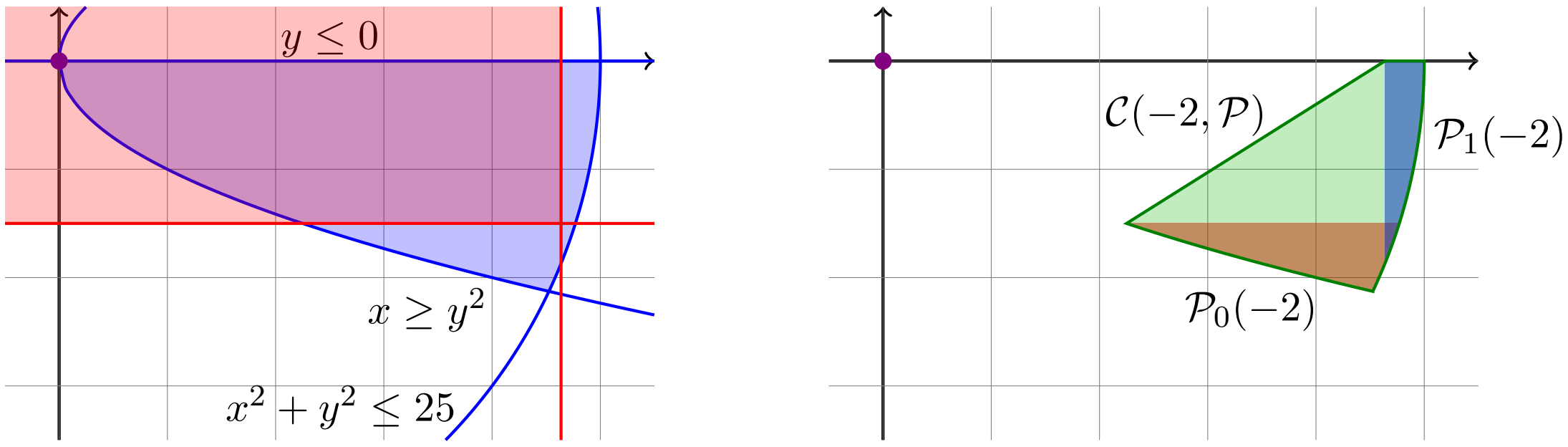
\begin{figure}[H]
    \centering
    \begin{subfigure}{0.48\textwidth}
    \begin{tikzpicture}[scale=1]
      \useasboundingbox (-0.5,-3.5) rectangle (5.5,0.5);
      \draw[thick, ->] (-0.5,0) -- (5.5,0);
      \draw[thick, <-] (0,0.5) -- (0,-3.5);
    
      \draw[gray, very thin] (-0.5,0.5) grid (5.5,-3.5);
      
      \begin{scope}
        \clip (0,0) circle[radius=5];
        \fill[blue, nearly transparent] plot[smooth, samples=100, domain=0:5, variable=\x] (\x,{-sqrt(\x)}) -- (5,0) -- (0,0);
      \end{scope}

      \draw[blue, thick] plot[smooth, samples=100, domain=0:5.5, variable=\x] (\x,{-sqrt(\x)});
      \draw[blue, thick] plot[smooth, samples=100, domain=0:0.5, variable=\x] (\x*\x,\x);

      \draw[blue, thick] (-0.5,0) -- (5.5,0);
      
      \node at (3.4,-2.3) {$x \geq y^2$};
      \node at (2.5, 0.2) {$y \leq 0$};
      \node at (2.6, -3.2) {$x^2 + y^2 \leq 25$};
      
      \draw[blue, thick] plot[smooth, samples=100, domain=-3.5:0.5, variable=\x] ({sqrt(25-\x*\x)},\x);

      \fill[red, nearly transparent] (-0.5,-1.5) rectangle (4.637,0.5);

      \draw[red, thick] (-0.5,-1.5) -- (5.5,-1.5);
      \draw[red, thick] (4.637,0.5) -- (4.637,-3.5);

      \fill[red!50!blue] (0,0) circle[radius=0.08];
    \end{tikzpicture}
    \end{subfigure}
    \begin{subfigure}{0.48\textwidth}
    \begin{tikzpicture}[scale=1]
      \useasboundingbox (-0.5,-3.5) rectangle (5.5,0.5);
      \draw[thick, ->] (-0.5,0) -- (5.5,0);
      \draw[thick, <-] (0,0.5) -- (0,-3.5);
    
      \draw[gray, very thin] (-0.5,0.5) grid (5.5,-3.5);
      
      \begin{scope}
        \clip (0,0) circle[radius=5];
        \clip (0,-1.5) rectangle (5,-3);
        \fill[red, semitransparent] plot[smooth, samples=100, domain=0:5, variable=\x] (\x,{-sqrt(\x)}) -- (5,0) -- (0,0);
      \end{scope}
      
      \begin{scope}
        \clip (0,0) circle[radius=5];
        \clip (4.637,0) rectangle (5,-3);
        \fill[blue, semitransparent] plot[smooth, samples=100, domain=0:5, variable=\x] (\x,{-sqrt(\x)}) -- (5,0) -- (0,0);
      \end{scope}
      
      \begin{scope}
        \clip (0,0) circle[radius=5];
        \clip (4.637,0) -- (2.25,-1.5) -- (5,-3) -- (5,0) -- cycle;
        \fill[green!70!black, nearly transparent] plot[smooth, samples=100, domain=0:5, variable=\x] (\x,{-sqrt(\x)}) -- (5,0) -- (0,0);
      \end{scope}
      \draw[green!50!black, thick] plot[smooth, samples=100, domain=2.25:4.525] (\x,{-sqrt(\x)}) -- plot[smooth, samples=100,domain=4.525:5] (\x,{-sqrt(25-\x*\x)}) -- (5,0) -- (4.637,0) -- cycle;

      \node at (2.8,-0.5) {$\mathcal C(-2, \mathcal P)$};
      \node at (3.4, -2.3) {$\mathcal P_0(-2)$};
      \node at (5.7, -0.7) {$\mathcal P_1(-2)$};

      \fill[red!50!blue] (0,0) circle[radius=0.08];
    \end{tikzpicture}
    \end{subfigure}
    \caption{On the left, an illustration of $\mathcal P$ (blue) and $S^+(-2)$ (red) for Example~\ref{ex:bilevel-free-geometry}. On the right, $\mathcal C(-2,\mathcal P)$ (green) in Example~\ref{ex:bilevel-free-geometry}, which is the closed convex hull of the union of both branches $\mathcal P_0(-2)$ (red) and $\mathcal P_1(-2)$ (blue). It is clear that $(x^*,y^*) = (0,0)$ (purple) is on the interior of $S^+(-2)$ and not in $\mathcal C(-2,\mathcal P)$.}
\end{figure}

The optimal solution to the continuous high-point relaxation is $(x^*,y^*) = (0,0)$, which has a (non-optimal) improving follower solution $\hat y = -2$. We then obtain the branches
$$ \mathcal P_0(-2) = \left\{(x,y) \in \mathcal P : y \leq -\frac{3}{2} \right\}, \qquad \mathcal P_1(-2) = \left\{(x,y) \in \mathcal P : x^2 \geq \frac{43}{2} \right\}. $$
In this particular case, both these branches are convex, but $\mathcal P_1(-2)$ is defined by a non-convex constraint. 

\end{example}

\section{Moment-based bilevel-free cuts for polynomial problems}
\label{sec:moments}

We develop moment--SOS relaxations for the disjunction in Section~\ref{sec:bilevelfree}, establish when they yield a separating cut, and show how to use the cuts in branch-and-cut.

Let $w^*:=(x^*,y^*)\in\mathcal H$ be bilevel infeasible and let $\hat y\in F(x^*)$ be an improving follower solution, that is,
$$
g(x^*,\hat y)<g(x^*,y^*).
$$
Let $\mathcal P\subseteq\mathcal P^0$ be a compact convex basic closed semialgebraic relaxation containing $w^*$. For notational convenience, we write $w=(x,y)\in\mathbb R^n$, where $n=n_1+n_2$.

\subsection{Moment relaxations of the disjunctive branches}
\label{subsec:moment-branches}

Recall from Section~\ref{sec:bilevelfree} that the improving follower solution $\hat y$ induces the disjunction
$$
D_0(\hat y)\ \vee\ \bigvee_{j\in J}D_j(\hat y),
$$
where
\begin{align}
D_0(\hat y)
&=
\left\{
w:
g(x,y)-g(x,\hat y)\leq\frac12
\right\},
\label{eq:moment-D0}\\
D_j(\hat y)
&=
\left\{
w:
p_j(x,\hat y)\leq-\frac12
\right\},
\qquad j\in J.
\label{eq:moment-Dj}
\end{align}
The corresponding branches of the current relaxation are therefore
\begin{equation}\label{eq:moment-branches}
\mathcal P_0(\hat y)=\mathcal P\cap D_0(\hat y),
\qquad
\mathcal P_j(\hat y)=\mathcal P\cap D_j(\hat y),
\quad j\in J.
\end{equation}
Empty branches can be discarded without changing the disjunction. In what follows, $\mathcal K(\hat y)\subseteq\{0\}\cup J$ denotes the set of indices corresponding to nonempty branches.

Assume that $\mathcal P$ admits the representation
\begin{equation}\label{eq:P-semialgebraic}
\mathcal P=
\left\{
w\in\mathbb R^n:
q_\ell(w)\geq0,\ \ell\in L
\right\},
\end{equation}
where the polynomials $q_\ell$ represent the continuous high-point relaxation together with any additional valid inequalities defining the current relaxation. Define
\begin{equation}\label{eq:qhat-definition}
q_0^{\hat y}(w):=
g(x,\hat y)-g(x,y)+\frac12,
\qquad
q_j^{\hat y}(w):=
-p_j(x,\hat y)-\frac12,
\quad j\in J.
\end{equation}
Then, for every $k\in\mathcal K(\hat y)$,
\begin{equation}\label{eq:Pk-semialgebraic}
\mathcal P_k(\hat y)
=
\left\{
w:
q_\ell(w)\geq0,\ \ell\in L,\;
q_k^{\hat y}(w)\geq0
\right\}.
\end{equation}
Thus, every branch is a basic closed semialgebraic set.

For $\ell\in L$ and $k\in\mathcal K(\hat y)$, let
$$
r_\ell:=\left\lceil\frac{\deg(q_\ell)}2\right\rceil,
\qquad
r_k^{\hat y}:=
\left\lceil\frac{\deg(q_k^{\hat y})}2\right\rceil,
$$
and define
\begin{equation}\label{eq:rmin}
r_{\min}:=
\max\left\{
\max_{\ell\in L}r_\ell,\;
\max_{k\in\mathcal K(\hat y)}r_k^{\hat y}
\right\}.
\end{equation}
The degree of a feasibility-branch polynomial can be strictly smaller than that of the corresponding follower constraint because the follower vector is fixed at $\hat y$. In particular, $\deg(q_j^{\hat y})\leq\deg(p_j)$. If $p_j$ is affine in $x$ for fixed follower variables, then $\deg(q_j^{\hat y})\leq1$. If $p_j$ is independent of the upper-level variables, as happens for a bound involving only follower variables, then $q_j^{\hat y}$ is constant. Its branch is then necessarily empty, in which case $j\notin\mathcal K(\hat y)$ and it can be removed from the disjunction.

For $r\geq r_{\min}$, the order-$r$ moment relaxation of branch
$\mathcal P_k(\hat y)$ is
\begin{equation}\label{eq:branch-moment-relaxation}
\mathcal M_r^k(\hat y)
=
\left\{
z:
\begin{array}{l}
z_{\boldsymbol 0}=1,\quad M_r(z)\succeq0,\\[1mm]
M_{r-r_\ell}(q_\ell z)\succeq0,\quad \ell\in L,\\[1mm]
M_{r-r_k^{\hat y}}(q_k^{\hat y}z)\succeq0
\end{array}
\right\}.
\end{equation}
Let $\mathcal P_{k,r}(\hat y)$ denote its projection onto the first-order moments,
\begin{equation}\label{eq:projected-moment-branch}
\mathcal P_{k,r}(\hat y)
:=
\left\{
w\in\mathbb R^n:
\exists z\in\mathcal M_r^k(\hat y)
\text{ with }z_{e_i}=w_i,\ i=1,\ldots,n
\right\}.
\end{equation}
The standard properties of the moment hierarchy give
\begin{equation}\label{eq:branch-moment-containment}
\operatorname{conv}\bigl(\mathcal P_k(\hat y)\bigr)
\subseteq
\mathcal P_{k,r+1}(\hat y)
\subseteq
\mathcal P_{k,r}(\hat y),
\qquad
k\in\mathcal K(\hat y).
\end{equation}

We therefore define the order-$r$ moment approximation of the complete disjunctive hull by
\begin{equation}\label{eq:moment-disjunctive-hull}
\mathcal C_r(\hat y,\mathcal P)
:=
\operatorname{conv}
\left(
\bigcup_{k\in\mathcal K(\hat y)}
\mathcal P_{k,r}(\hat y)
\right).
\end{equation}
Recall that the exact disjunctive hull is
\begin{equation}\label{eq:exact-disjunctive-hull-moment}
\mathcal C(\hat y,\mathcal P)
=
\operatorname{clconv}
\left(
\bigcup_{k\in\mathcal K(\hat y)}
\mathcal P_k(\hat y)
\right).
\end{equation}

For the convergence results below, we assume that the quadratic module associated with each branch description \eqref{eq:Pk-semialgebraic} is Archimedean. In the bounded setting considered here, this condition can be enforced by including a redundant constraint of the form $R^2-\|w\|_2^2\geq0$ in the description of $\mathcal P$ for a sufficiently large $R$.

\begin{proposition}\label{prop:disjunctive-moment-convergence}
Suppose that the quadratic modules associated with all nonempty branches
$\mathcal P_k(\hat y)$, $k\in\mathcal K(\hat y)$, are Archimedean. Then, for every $r\geq r_{\min}$,
\begin{equation}\label{eq:moment-disjunctive-nesting}
\mathcal C(\hat y,\mathcal P)
\subseteq
\mathcal C_{r+1}(\hat y,\mathcal P)
\subseteq
\mathcal C_r(\hat y,\mathcal P),
\end{equation}
and
\begin{equation}\label{eq:moment-disjunctive-convergence}
\bigcap_{r\geq r_{\min}}
\mathcal C_r(\hat y,\mathcal P)
=
\mathcal C(\hat y,\mathcal P).
\end{equation}
\end{proposition}

\begin{proof}
The inclusions in \eqref{eq:moment-disjunctive-nesting} follow directly from \eqref{eq:branch-moment-containment}.

Under the Archimedean assumption, the projected moment relaxations satisfy
\begin{equation}\label{eq:branch-moment-limit}
\bigcap_{r\geq r_{\min}}
\mathcal P_{k,r}(\hat y)
=
\operatorname{conv}\bigl(\mathcal P_k(\hat y)\bigr),
\qquad
k\in\mathcal K(\hat y).
\end{equation}
By Archimedeanity, for each branch there are $R_k>0$ and a finite order $t_k$ with $R_k^2-\|w\|_2^2\in Q_{t_k}(q)$ for its generators $q$. Applying the Riesz functional to this certificate and using $M_r(z)\succeq0$ gives $\|w\|_2^2\leq R_k^2$ on $\mathcal P_{k,r}(\hat y)$ for $r\geq t_k$.

It remains to prove the reverse inclusion in \eqref{eq:moment-disjunctive-convergence}. Let
$w\in\bigcap_{r\geq r_{\min}}\mathcal C_r(\hat y,\mathcal P)$. For every $r$, there exist coefficients
$\lambda_{k,r}\geq0$, $k\in\mathcal K(\hat y)$, with
$\sum_k\lambda_{k,r}=1$, and points
$w_{k,r}\in\mathcal P_{k,r}(\hat y)$ such that
\begin{equation}\label{eq:convex-combination-Cr}
w=\sum_{k\in\mathcal K(\hat y)}\lambda_{k,r}w_{k,r}.
\end{equation}
By compactness of the simplex and uniform boundedness of the points $w_{k,r}$, there exists a subsequence along which
$\lambda_{k,r}\to\bar\lambda_k$ and
$w_{k,r}\to\bar w_k$ for every $k$. We next show that each $\bar w_k$ belongs to the convex hull of its branch. If $\bar w_k$ were outside $\operatorname{conv}(\mathcal P_k(\hat y))$, compactness would give an affine function strictly positive on the branch and negative at $\bar w_k$. Putinar's Positivstellensatz places this function in the branch's truncated quadratic module at some finite order. Applying the Riesz functional at every sufficiently large order shows that the function is nonnegative at $w_{k,r}$, and hence at $\bar w_k$, a contradiction.

Passing to the limit in \eqref{eq:convex-combination-Cr} gives
$$
w=\sum_{k\in\mathcal K(\hat y)}\bar\lambda_k\bar w_k
\in
\operatorname{conv}
\left(
\bigcup_{k\in\mathcal K(\hat y)}
\mathcal P_k(\hat y)
\right).
$$
Since the branches are compact and their number is finite, this convex hull is compact and hence closed. Therefore $w\in\mathcal C(\hat y,\mathcal P)$.
\end{proof}

Proposition~\ref{prop:disjunctive-moment-convergence} shows that the sets
$\mathcal C_r(\hat y,\mathcal P)$ form a nested sequence of convex semidefinite-representable outer approximations converging to the exact disjunctive hull.

\subsection{A cut-generating semidefinite optimization problem}
\label{subsec:cut-generating-sdp}

We next derive separating inequalities directly from SOS certificates. We seek an affine inequality
\begin{equation}\label{eq:affine-cut}
h(w):=\tau+\alpha^\top w\geq0
\end{equation}
that is valid for every branch of the disjunction and violated by $w^*$.

For $k\in\mathcal K(\hat y)$, let $Q_r^k(\hat y)$ denote the order-$r$ truncated quadratic module associated with \eqref{eq:Pk-semialgebraic}, namely
\begin{equation}\label{eq:Qr-k}
Q_r^k(\hat y)
=
\left\{
\sigma_{k0}
+
\sum_{\ell\in L}\sigma_{k\ell}q_\ell
+
\sigma_{kk}q_k^{\hat y}:
\begin{array}{l}
\sigma_{k0},\sigma_{k\ell},\sigma_{kk}\ \text{SOS},\\
\deg(\sigma_{k0})\leq2r,\\
\deg(\sigma_{k\ell}q_\ell)\leq2r,\ \ell\in L,\\
\deg(\sigma_{kk}q_k^{\hat y})\leq2r
\end{array}
\right\}.
\end{equation}
Membership of $h$ in $Q_r^k(\hat y)$ certifies that $h$ is nonnegative on
$\mathcal P_k(\hat y)$. Requiring the same affine function to have a certificate on each branch gives
\begin{equation}\label{eq:common-sos-certificate}
h\in
\bigcap_{k\in\mathcal K(\hat y)}
Q_r^k(\hat y).
\end{equation}

The same certificate is in fact valid for the projected moment relaxation. To see this, let $w\in\mathcal P_{k,r}(\hat y)$ and let $z\in\mathcal M_r^k(\hat y)$ be a corresponding moment sequence. If $h\in Q_r^k(\hat y)$, applying the Riesz functional $L_z$ to an SOS representation of $h$ gives $L_z(h)\geq0$, because the moment and localizing matrices in \eqref{eq:branch-moment-relaxation} are positive semidefinite. Since $h$ is affine and the first moments of $z$ equal $w$,
$$
L_z(h)=\tau+\alpha^\top w=h(w).
$$
Consequently,
\begin{equation}\label{eq:cut-valid-Cr}
h(w)\geq0
\qquad
\text{for all }w\in\mathcal C_r(\hat y,\mathcal P)
\end{equation}
whenever \eqref{eq:common-sos-certificate} holds.

To generate a separating inequality, we minimize the value of $h$ at $w^*$. Since positive multiples of a valid inequality remain valid, a normalization is required. We normalize the normal vector by $\|\alpha\|_2\leq1$. When at least one branch is nonempty, validity at any fixed point of that branch and the bound on $\|\alpha\|_2$ give a lower bound on the intercept. The resulting order-$r$ cut-generating problem is
\begin{align}
\zeta_r(w^*,\hat y):=
\min_{\tau,\alpha}\quad
& \tau+\alpha^\top w^*
\label{eq:CGP-SOS}\\
\text{s.t.}\quad
& \tau+\alpha^\top w\in Q_r^k(\hat y),
&& k\in\mathcal K(\hat y), \notag\\
& \|\alpha\|_2\leq1. \notag
\end{align}

The zero inequality is feasible, and hence
\begin{equation}\label{eq:zeta-nonpositive}
\zeta_r(w^*,\hat y)\leq0.
\end{equation}
If $\zeta_r(w^*,\hat y)<0$, any optimal solution $(\tau^r,\alpha^r)$ yields the valid bilevel-free cut
\begin{equation}\label{eq:moment-bilevel-cut}
\tau^r+(\alpha^r)^\top w\geq0,
\end{equation}
which separates $w^*$.

Problem \eqref{eq:CGP-SOS} admits an explicit semidefinite representation. Indeed, every SOS multiplier can be written in Gram form
$$
\sigma(w)=v_d(w)^\top Qv_d(w),
\qquad Q\succeq0,
$$
with $d$ chosen according to the corresponding degree bound in
\eqref{eq:Qr-k}. Substituting these representations into
\eqref{eq:common-sos-certificate} and matching polynomial coefficients yields linear equations in $(\tau,\alpha)$ and the Gram matrices, together with positive semidefinite constraints. The normalization
$\|\alpha\|_2\leq1$ is second-order-cone representable and, equivalently, semidefinite representable. Thus, \eqref{eq:CGP-SOS} can be solved as a semidefinite optimization problem.

The truncated quadratic modules are nested,
\begin{equation}\label{eq:module-nesting}
Q_r^k(\hat y)\subseteq Q_{r+1}^k(\hat y),
\qquad
k\in\mathcal K(\hat y),
\end{equation}
and therefore the feasible region of \eqref{eq:CGP-SOS} expands with $r$. Consequently,
\begin{equation}\label{eq:zeta-monotonicity}
\zeta_{r+1}(w^*,\hat y)
\leq
\zeta_r(w^*,\hat y)
\leq0.
\end{equation}
Hence, increasing the relaxation order can only strengthen the separation obtained from the cut-generating problem.

\begin{example} \label{ex:cut-generation}

Consider the same bilevel problem presented on Example~\ref{ex:bilevel-free-geometry}, its continuous HPR feasible region $\mathcal P$ and the bilevel-free set $S^+(\hat y)$. As mentioned before, the continuous HPR relaxation has optimal solution $w^* = (0,0)$ and one can choose an improving follower solution $\hat y = -2$.

Solving~\eqref{eq:CGP-SOS} with $r=1$ returns the cut $\tau^1 + (\alpha^1)^\top w \approx 0.66 x - 0.60 y$, which is non-negative on $\mathcal C_1(-2, \mathcal P)$ and $\mathcal C(-2, \mathcal P)$. However, it is clear that $\zeta_1(w^*, -2) \approx 0.66 \cdot 0 - 0.60 \cdot 0 = 0$, meaning this cut does not separate $w^*$.

Generating a cut with order $r=2$ instead results in the cut $\tau^2 + (\alpha^2)^\top w \approx -2.70 + 0.83x - 0.55 y$. This cut is non-negative on both $\mathcal C_2(-2, \mathcal P)$ and $\mathcal C(-2, \mathcal P)$ and has
\[ \zeta_2(w^*, -2) \approx -2.70 + 0.83 \cdot 0 - 0.55 \cdot 0 = -2.70 < 0. \]
Therefore, this second-order cut has managed to separate $w^*$ from $\mathcal C(-2, \mathcal P)$. In this case, this difference in the depth between the first and second-order cuts implies that $\mathcal C(-2,\mathcal P) \subseteq \mathcal C_2(-2, \mathcal P) \subset \mathcal C_1(-2, \mathcal P)$, meaning that the second-order relaxation has been strictly stronger than the first-order one.

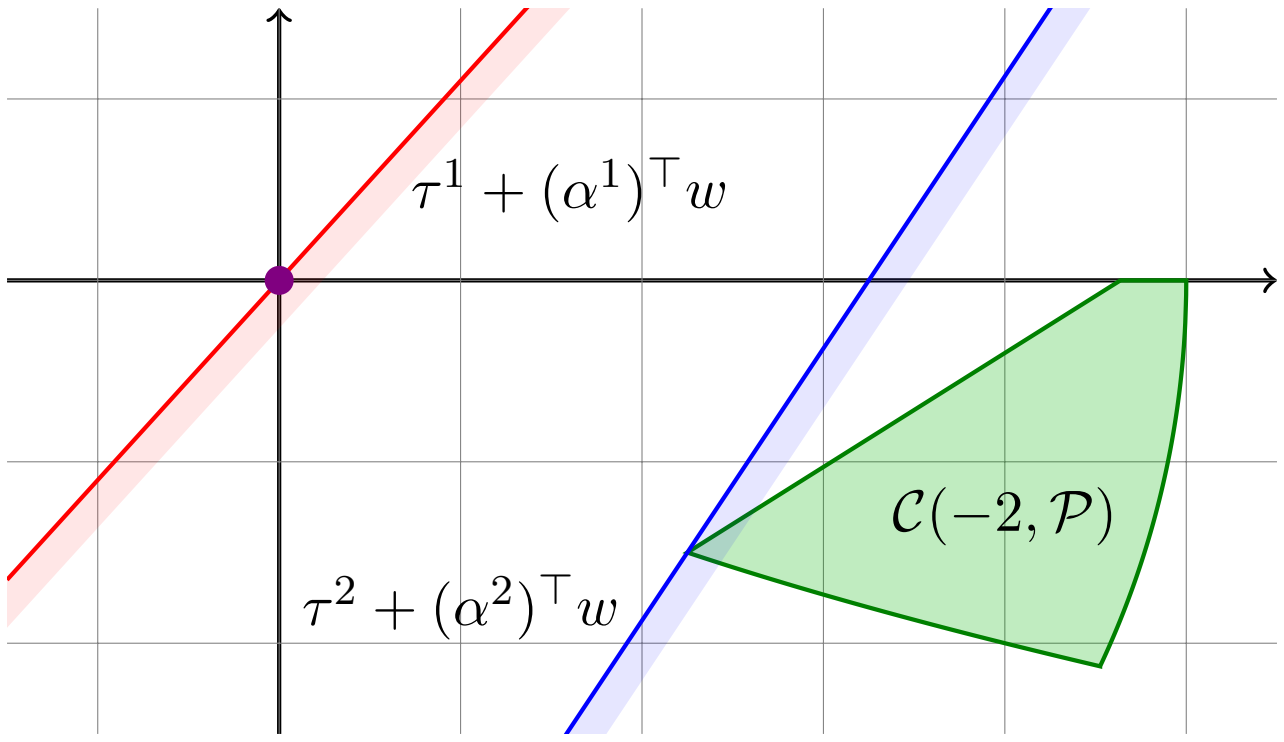
\begin{figure}[H]
    \centering

    \begin{tikzpicture}[scale=1.2]
      \useasboundingbox (-1.5,-2.5) rectangle (5.5,1.5);
      \draw[thick, ->] (-1.5,0) -- (5.5,0);
      \draw[thick, <-] (0,1.5) -- (0,-2.5);
    
      \draw[gray, very thin] (-1.5,1.5) grid (5.5,-2.5);
      
      \begin{scope}
        \clip (0,0) circle[radius=5];
        \clip (4.637,0) -- (2.25,-1.5) -- (5,-3) -- (5,0) -- cycle;
        \fill[green!70!black, nearly transparent] plot[smooth, samples=100, domain=0:5, variable=\x] (\x,{-sqrt(\x)}) -- (5,0) -- (0,0);
      \end{scope}
      \draw[green!50!black, thick] plot[smooth, samples=100, domain=2.25:4.525] (\x,{-sqrt(\x)}) -- plot[smooth, samples=100,domain=4.525:5] (\x,{-sqrt(25-\x*\x)}) -- (5,0) -- (4.637,0) -- cycle;

      \begin{scope}
        \clip (-1.5,-2.5) rectangle (5.5,1.5);
        \draw[red, thick] plot[samples=5, domain=-1.5:5.5] (\x,{1.1005*\x}); 
        \fill[red, very nearly transparent] plot[smooth, samples=5, domain=-2:5.5, variable=\x] (\x,{1.1005*\x}) -- ({5.5+0.6*0.2},{1.1005*5.5-0.66*0.2}) -- plot[smooth, samples=5, domain=5.5:-2, variable=\x] ({\x+0.6*0.2},{1.1005*\x-0.66*0.2}) -- cycle;
        \draw[blue, thick] plot[samples=5, domain=-1.5:5.5] (\x,{-4.875+1.5*\x}); 
        \fill[blue, very nearly transparent] plot[smooth, samples=5, domain=-2:5.5, variable=\x] (\x,{-4.875+1.5*\x}) -- ({5.5+0.55*0.2},{-4.875+1.5*5.5-0.83*0.2}) -- plot[smooth, samples=5, domain=5.5:-1.5, variable=\x] ({\x+0.55*0.2},{-4.875+1.5*\x-0.83*0.2}) -- cycle;
      \end{scope}

      \node at (4,-1.3) {$\mathcal C(-2, \mathcal P)$};

      \node at (1.6,0.5) {$\tau^1 + (\alpha^1)^\top w$};
      \node at (1,-1.8) {$\tau^2 + (\alpha^2)^\top w$};

      \fill[red!50!blue] (0,0) circle[radius=0.08];
    \end{tikzpicture}
    \caption{Illustration of $\mathcal C(-2,\mathcal P)$ (green) and both order-1 (red) and order-2 (blue) cuts obtained in Example~\ref{ex:cut-generation}. The side on which the cuts are positive is highlighted. The second order cut clearly separates $w^* = (0,0)$ (purple), while the first order cut does not.}
\end{figure}

\end{example}

\subsection{Finite-order separation}
\label{subsec:finite-separation}

The convergence of the moment hierarchy is asymptotic. For cut generation, however, the relevant question is whether a point lying outside the exact disjunctive hull can be separated at some finite relaxation order. The next theorem gives an affirmative answer under the Archimedean assumption.

\begin{theorem}[Finite-order separation]
\label{thm:finite-order-separation}
Let $w^*:=(x^*,y^*)\in\mathcal H\cap\mathcal P$ be bilevel infeasible and let $\hat y$ be an improving follower solution for $w^*$. Suppose that the quadratic modules associated with all nonempty branches
$\mathcal P_k(\hat y)$, $k\in\mathcal K(\hat y)$, are Archimedean. If
\begin{equation}\label{eq:outside-exact-hull}
w^*\notin\mathcal C(\hat y,\mathcal P),
\end{equation}
then there exist a finite order $r\geq r_{\min}$ and an affine function
$h(w)=\tau+\alpha^\top w$ satisfying
\begin{equation}\label{eq:finite-separation-cut}
h(w^*)<0,
\qquad
h\in Q_r^k(\hat y)
\quad
\text{for every }k\in\mathcal K(\hat y).
\end{equation}
Consequently,
$$
\zeta_r(w^*,\hat y)<0,
$$
and the order-$r$ cut-generating SDP produces a valid inequality separating $w^*$.
\end{theorem}

\begin{proof}
Under the Archimedean assumption, every branch
$\mathcal P_k(\hat y)$ is compact. Since the number of branches is finite,
$\mathcal C(\hat y,\mathcal P)$ is a compact convex set. By
\eqref{eq:outside-exact-hull} and the strong separation theorem, there exist
$\bar\tau\in\mathbb R$, $\bar\alpha\in\mathbb R^n$, and $\delta>0$ such that the affine function
$\bar h(w):=\bar\tau+\bar\alpha^\top w$ satisfies
\begin{equation}\label{eq:strong-affine-separation}
\bar h(w^*)<0,
\qquad
\bar h(w)\geq\delta
\quad
\text{for all }w\in\mathcal C(\hat y,\mathcal P).
\end{equation}
In particular, $\bar h$ is strictly positive on every nonempty branch
$\mathcal P_k(\hat y)$.

Putinar's Positivstellensatz therefore implies
$$
\bar h\in Q^k(\hat y)
\qquad
\text{for every }k\in\mathcal K(\hat y),
$$
where $Q^k(\hat y)$ denotes the full quadratic module associated with branch $k$. Each SOS representation involves finitely many polynomials of finite degree. Since $\mathcal K(\hat y)$ is finite, there exists a common finite order $\bar r$ such that
$$
\bar h\in Q_{\bar r}^k(\hat y)
\qquad
\text{for every }k\in\mathcal K(\hat y).
$$

Finally, multiplying $\bar h$ by a sufficiently small positive scalar, if necessary, gives
$\|\bar\alpha\|_2\leq1$ without changing the sign of
$\bar h(w^*)$ or the validity of its SOS certificates. The scaled inequality is therefore feasible for \eqref{eq:CGP-SOS} at order $\bar r$ and has a strictly negative objective value. Hence
$\zeta_{\bar r}(w^*,\hat y)<0$.
\end{proof}

The extreme-point property established in
Proposition~\ref{prop:extreme-separation} provides an important sufficient condition for \eqref{eq:outside-exact-hull}.

\begin{corollary}\label{cor:extreme-finite-order}
Let $\mathcal P$ be compact and convex, let
$w^*:=(x^*,y^*)\in\mathcal H\cap\mathcal P$ be a bilevel-infeasible extreme point of $\mathcal P$, and let $\hat y$ be an improving follower solution for $w^*$. If the quadratic modules associated with all nonempty branches
$\mathcal P_k(\hat y)$ are Archimedean, then
$$
\zeta_r(w^*,\hat y)<0
$$
for some finite order $r$.
\end{corollary}

\begin{proof}
Proposition~\ref{prop:extreme-separation} gives
$w^*\notin\mathcal C(\hat y,\mathcal P)$. The result follows from
Theorem~\ref{thm:finite-order-separation}.
\end{proof}

Finite-order separation can also be characterized directly in terms of the exact disjunctive hull.

\begin{corollary}\label{cor:finite-order-characterization}
Let $w^*:=(x^*,y^*)\in\mathcal H\cap\mathcal P$ be bilevel infeasible and let $\hat y$ be an improving follower solution. Suppose that the quadratic modules associated with all nonempty branches are Archimedean. Then
\begin{equation}\label{eq:finite-order-equivalence}
w^*\notin\mathcal C(\hat y,\mathcal P)
\quad\Longleftrightarrow\quad
\zeta_r(w^*,\hat y)<0
\ \text{for some finite }r.
\end{equation}
\end{corollary}

\begin{proof}
The forward implication follows from
Theorem~\ref{thm:finite-order-separation}. Conversely, suppose that
$\zeta_r(w^*,\hat y)<0$ for some $r$. By \eqref{eq:cut-valid-Cr}, the corresponding affine inequality is nonnegative on
$\mathcal C_r(\hat y,\mathcal P)$ and hence on
$\mathcal C(\hat y,\mathcal P)\subseteq\mathcal C_r(\hat y,\mathcal P)$, while it is strictly negative at $w^*$. Therefore
$w^*\notin\mathcal C(\hat y,\mathcal P)$.
\end{proof}

\subsection{Adaptive relaxation order}
\label{subsec:adaptive-order}

The dimension of the moment and localizing matrices grows rapidly with the relaxation order. Solving \eqref{eq:CGP-SOS} directly at a high order may therefore be unnecessarily expensive. The nested structure of the hierarchy suggests an adaptive procedure that starts from the smallest admissible order and increases it only when the current relaxation fails to separate the point.

For an improving follower solution $\hat y$, we initialize the procedure at
\begin{equation}\label{eq:initial-order}
r_0
:=
\max\left\{
\max_{\ell\in L}
\left\lceil\frac{\deg(q_\ell)}2\right\rceil,\;
\max_{k\in\mathcal K(\hat y)}
\left\lceil\frac{\deg(q_k^{\hat y})}2\right\rceil
\right\}.
\end{equation}
At order $r=r_0$, we solve \eqref{eq:CGP-SOS}. If
$\zeta_r(w^*,\hat y)<0$, the cut \eqref{eq:moment-bilevel-cut} is added to the current relaxation. Otherwise, the relaxation order is increased and the cut-generating problem is solved again.

This strategy is consistent with both the primal and dual hierarchies. On the primal side,
$$
\mathcal C_{r+1}(\hat y,\mathcal P)
\subseteq
\mathcal C_r(\hat y,\mathcal P),
$$
so increasing $r$ tightens the semidefinite outer approximation of the exact disjunctive hull. On the dual side,
$Q_r^k(\hat y)\subseteq Q_{r+1}^k(\hat y)$, so the family of affine inequalities admitting common SOS certificates expands with $r$. Equivalently, \eqref{eq:zeta-monotonicity} shows that the optimal separation value is nonincreasing with the relaxation order.

The finite-order separation theorem guarantees termination of this order-increase procedure whenever the exact disjunctive hull separates the current point.

\begin{corollary}\label{cor:adaptive-finite}
Let the assumptions of Theorem~\ref{thm:finite-order-separation} hold and suppose that
$w^*\notin\mathcal C(\hat y,\mathcal P)$. Then the adaptive procedure starting at $r_0$ generates a separating cut after finitely many increases of the relaxation order.
\end{corollary}

\begin{proof}
By Theorem~\ref{thm:finite-order-separation}, there exists a finite order
$\bar r$ such that $\zeta_{\bar r}(w^*,\hat y)<0$. Hence, any increasing sequence of relaxation orders that eventually reaches $\bar r$ generates a separating cut after finitely many steps.
\end{proof}

If $w^*\in\mathcal C(\hat y,\mathcal P)$, no affine inequality valid for all branches can separate $w^*$, irrespective of the relaxation order. Therefore, the condition
$\zeta_r(w^*,\hat y)=0$ at a particular finite order does not distinguish between two possibilities: the current moment relaxation may still be too weak to separate a point lying outside the exact disjunctive hull, or the point may belong to the exact disjunctive hull itself. Corollary~\ref{cor:finite-order-characterization} shows that, in the former case, separation is eventually achieved at some finite order.

The hierarchy therefore provides a systematic mechanism for balancing cut strength and computational effort: low-order moment relaxations are attempted first, while increasingly stronger semidefinite relaxations are invoked only when required to certify separation.

\subsection{Conic simplifications and hybrid certificates}
\label{sec:conic}

The moment--SOS construction applies uniformly to polynomial branches, but it is unnecessarily expensive when some branches already have exact conic representations. This situation arises naturally when the high-point relaxation is conic representable and a lower-level constraint produces an affine disjunctive branch. We now show how conic duality can replace the SOS certificate on precisely those branches.

Let $k\in\mathcal K(\hat y)$ and suppose that the corresponding branch has the lifted conic representation
\begin{equation}\label{eq:conic-branch}
\mathcal P_k(\hat y)
=
\left\{
w\in\mathbb R^n:
\exists u_k\in\mathbb R^{s_k},\;
A_k w+B_k u_k+b_k\in\mathcal K_k
\right\},
\end{equation}
where $\mathcal K_k$ is a closed convex cone. Products of nonnegative orthants, second-order cones, and positive semidefinite cones are included in this notation. Under the usual conic constraint qualification, the affine inequality $h(w)=\tau+\alpha^\top w\geq0$ is valid on \eqref{eq:conic-branch} if and only if there exists $\lambda_k\in\mathcal K_k^*$ such that \citep[see, e.g.,][]{Ben-Tal2001-ey}
\begin{equation}\label{eq:conic-certificate}
A_k^\top\lambda_k=\alpha,
\qquad
B_k^\top\lambda_k=0,
\qquad
\tau\geq b_k^\top\lambda_k.
\end{equation}
Without a constraint qualification, \eqref{eq:conic-certificate} remains sufficient for validity. Indeed, for every feasible $(w,u_k)$,
$$
\alpha^\top w+b_k^\top\lambda_k
=
\lambda_k^\top(A_kw+B_ku_k+b_k)\geq0,
$$
and hence $h(w)\geq\tau-b_k^\top\lambda_k\geq0$.

To relate this representation to the lower-level model, consider a conic high-point relaxation
\begin{equation}\label{eq:conic-hpr}
\mathcal P=
\left\{w:\exists u,\;Aw+Bu+b\in\mathcal K\right\}.
\end{equation}
If $-p_j(x,\hat y)-1/2=d_j^\top w+\delta_j$ is affine in $w$ (equivalently, affine in $x$, because $\hat y$ is fixed), then
\begin{equation}\label{eq:affine-conic-branch}
\mathcal P_j(\hat y)
=
\left\{w:\exists u,\;
(Aw+Bu+b,\;d_j^\top w+\delta_j)
\in\mathcal K\times\mathbb R_+
\right\}.
\end{equation}
Under the stated constraint qualification, \eqref{eq:conic-certificate} gives an exact finite-dimensional certificate for branch $j$. The same observation applies to the objective branch whenever $g(x,\hat y)-g(x,y)+1/2\geq0$ has a conic representation, possibly after introducing epigraph variables.

This shortcut requires care. If a follower constraint is written directly as
$$
A_jx+B_jz+c_j\in\mathcal L_j,
$$
then the associated feasibility branch asserts that
$A_jx+B_j\hat y+c_j$ does not lie in a suitable strict interior of $\mathcal L_j$. The complement of a general second-order or semidefinite cone is nonconvex and is not itself a conic constraint. Consequently, conic representability of the follower problem does not by itself make every disjunctive branch conic representable. With conic $\mathcal P$, scalar affine follower constraints yield branches formed by intersecting $\mathcal P$ with a half-space. The direct certificate also applies whenever an independent conic formulation of the branch is available. All remaining branches continue to be treated by the moment hierarchy.

Let $\mathcal K_{\rm conic}(\hat y)$ denote the indices of branches for which a representation of the form \eqref{eq:conic-branch} is available, and let
$\mathcal K_{\rm poly}(\hat y):=\mathcal K(\hat y)\setminus\mathcal K_{\rm conic}(\hat y)$. The hybrid order-$r$ cut-generating problem is
\begin{align}
\min_{\tau,\alpha,\lambda}\quad
&\tau+\alpha^\top w^* \label{eq:hybrid-CGP}\\
\text{s.t.}\quad
&\tau+\alpha^\top w\in Q_r^k(\hat y),
&&k\in\mathcal K_{\rm poly}(\hat y),\notag\\
&A_k^\top\lambda_k=\alpha,
\quad B_k^\top\lambda_k=0,
&&k\in\mathcal K_{\rm conic}(\hat y),\notag\\
&\tau\geq b_k^\top\lambda_k,
\quad \lambda_k\in\mathcal K_k^*,
&&k\in\mathcal K_{\rm conic}(\hat y),\notag\\
&\|\alpha\|_2\leq1.\notag
\end{align}
Every feasible solution of \eqref{eq:hybrid-CGP} defines an inequality valid on every disjunctive branch. A negative optimal value therefore yields a separating cut. Compared with \eqref{eq:CGP-SOS}, the hybrid problem removes one family of moment and localizing matrices for each conic-representable branch. Different polynomial branches may also use different relaxation orders, so effort can be concentrated on the branches that actually require higher-degree certificates.

\subsection{Integration in a branch-and-cut method}
\label{sec:algorithm}

The separation mechanism can be embedded in an exact branch-and-cut framework. At a node, let $\mathcal P$ include the continuous high-point relaxation, the node bounds, and all cuts inherited by that node. Solving the node relaxation gives a point $w^*=(x^*,y^*)$. If $w^*$ is integral, the follower problem is solved with $x=x^*$. Either $y^*$ is follower optimal, in which case $w^*$ is bilevel feasible, or the follower solution $\hat y$ improves $y^*$ and generates the disjunction in \eqref{eq:bilevel-disjunction}. The adaptive SDP \eqref{eq:CGP-SOS}, or its hybrid version \eqref{eq:hybrid-CGP}, is then used to separate $w^*$.

\begin{algorithm}
\caption{Node processing with adaptive bilevel-free separation}
\label{alg:node-processing}
\begin{algorithmic}[1]
\Require Node relaxation $\mathcal P$, incumbent value $\bar f$, maximum order $r_{\max}$
\State Solve $\min\{f(w):w\in\mathcal P\}$ and obtain $w^*=(x^*,y^*)$
\If{the node is infeasible or its bound is not better than $\bar f$}
    \State prune the node
\ElsIf{$w^*$ is not integral}
    \State branch on a fractional component
\Else
    \State solve the follower problem at $x^*$ and obtain $\hat y\in\Omega(x^*)$ \label{alg:node-processing:follower}
    \If{$g(x^*,y^*)=g(x^*,\hat y)$} \label{alg:node-processing:follower-opt}
        \State accept $w^*$ as bilevel feasible and update the incumbent if improving
    \Else
        \State construct the nonempty branches $\mathcal P_k(\hat y)$
        \If{all branches are empty}
            \State fathom the node and return
        \EndIf
        \State set $r\gets r_0$ from \eqref{eq:initial-order}
        \While{$r\leq r_{\max}$ and no separating cut has been found}
	    \State solve \eqref{eq:CGP-SOS} or \eqref{eq:hybrid-CGP} at order $r$ \label{alg:node-processing:cutgen}
            \If{the optimal value is negative}
                \State add the resulting inequality locally and reoptimize the node
            \Else
                \State $r\gets r+1$
            \EndIf
        \EndWhile
        \If{no cut has been found}
            \State branch or invoke an alternative exact separation step
        \EndIf
    \EndIf
\EndIf
\end{algorithmic}
\end{algorithm}

The cuts should be local whenever their certificates use node-specific branching bounds. The extreme-point hypothesis in Corollary~\ref{cor:extreme-finite-order} is naturally met when a linear upper-level objective is optimized over a compact convex node relaxation and an extreme optimal solution is selected. If the relaxation returns a nonextreme point of an optimal face, successive lexicographic minimizations of the coordinates over that face select an extreme optimal point.

An optimal follower solution $\hat y$ can also improve the incumbent: if $(x^*,\hat y)$ satisfies the upper-level constraints, it is bilevel feasible and may be evaluated before separation. Separation at fractional leader points is possible when the follower problem is well defined there, but restricting the oracle to integral $x^*$ avoids solving additional follower problems and preserves the direct integer-valued-margin argument of Section~\ref{sec:bilevelfree}.

If all disjunctive branches are empty, their union contains no bilevel-feasible point and the node can be fathomed. Furthermore, as the branch-and-cut search deepens, some variables might be fixed. Most MIP solvers will detect these cases and locally simplify the problem, resulting in effectively smaller model sizes in deeper nodes. Without any modification, the cut-generating optimization problem does not exploit this. Since the semidefinite matrix variables involved have size proportional to $n^{r}$, locally removing fixed variables at each node is particularly desirable.

Algorithm \ref{alg:node-processing} shows the pseudocode for the branch-and-cut method developed to solve the bilevel problem.  In a variant of this algorithm, the follower problem does not need to be solved to optimality. Instead, at line~\ref{alg:node-processing:follower} one can simply find an improving solution $\hat y$ to the node's solution $(x^*,y^*)$, in which case all prior separation results still apply. However, one would still need to check the lower-level optimality of $(x^*,y^*)$ at line~\ref{alg:node-processing:follower-opt}.

\section{Computational study}\label{sec:computational}

\subsection{Implementation} \label{sec:implementation}

The methodology applies to integer bilevel problems with multivariate polynomial data of arbitrary degree. The smallest admissible relaxation order is the value $r_0$ in~\eqref{eq:initial-order}, which accounts for the degrees of the polynomials defining the current relaxation and of all nonempty disjunctive branches. Since the size of the cut-generating optimization problem grows on the order of $n^{2r_0}$, the method is computationally most attractive for low-degree problems and small or moderate dimension.

Algorithm~\ref{alg:node-processing} can be embedded in a branch-and-cut method using a solver that handles the relevant polynomially constrained integer subclass and, during its branch-and-bound search, allows the user to (i) query the position of the current node in the tree, including its ancestors and variable bounds, and (ii) add locally valid cuts at that node.

Given these requirements, we focus on quadratically constrained problems and use \emph{CPLEX}. Node information is propagated through \texttt{BranchCallback}, and node-local inequalities are added through the \texttt{add\_local} method of \texttt{LazyConstraintCallback}.

Accordingly, we implemented a branch-and-cut procedure based on Algorithm~\ref{alg:node-processing} in \emph{Python 3.14}, using \emph{IBM ILOG CPLEX 22.2.0} with its \emph{Python API} and \emph{MOSEK 11.2} with its \emph{Python Fusion API}. \emph{CPLEX} performs the branch-and-bound search and solves the follower problems at line~\ref{alg:node-processing:follower} of Algorithm~\ref{alg:node-processing}, while \emph{MOSEK} solves the semidefinite cut-generating optimization problems at line~\ref{alg:node-processing:cutgen}. Through \texttt{BranchCallback}, each node carries a list of the variable bounds resulting from branching and a list of previously generated cuts, both inherited from parent to child nodes. The remainder of Algorithm~\ref{alg:node-processing} is carried out inside \texttt{LazyConstraintCallback}.

The procedure also updates the incumbent whenever an ``artificial'' solution $(x^*,\hat y)$ is found to be bilevel feasible, as explained in Section~\ref{sec:algorithm}, and reduces the cut-generating optimization problem when variables are fixed at a node of the branch-and-bound tree. In this implementation, empty branches are not detected and discarded when Algorithm~\ref{alg:node-processing} is invoked. Instead, cut-generation problems~\eqref{eq:CGP-SOS} or~\eqref{eq:hybrid-CGP} involve all branches. Since any cut is vacuously positive on an empty region, this does not affect the resulting cuts. If all branches are empty, any cut is feasible for the cut-generation problem, making it unbounded. This way, the implementation fathoms the node when the cut-generating problem is found to be unbounded.

However, a low-order moment relaxation of an empty semialgebraic set may not be empty. Therefore, for every application of Algorithm~\ref{alg:node-processing}, one can only certify that all branches are empty once an empty relaxation is found and the cut-generation problem is unbounded. Even when all branches are empty, it is possible for an early relaxation to be nonempty but separate enough from $(x^*, y^*)$ for the algorithm to return a finite cut and proceed without fathoming the node. This simply delays the fathoming of the branch-and-bound subtree. In a worst-case scenario, the algorithm will fail to detect emptiness at every application of the algorithm in this subtree, which will be eventually exhausted and fathomed.



\subsection{Experiment Design}

As stated above, the numerical experiments are deliberately limited 
to a quadratically constrained subclass. To isolate the treatment of 
nonlinear follower feasibility, all objectives and upper-level 
constraints are linear, while the follower constraints are convex 
quadratic. Hence, every instance has the form~\eqref{eq:ibp}, with 
$w := (x,y) \in \mathbb R^n$ and the data specifications summarized 
in Table~\ref{tab:instance_design}.

\begin{table}[htbp]
    \centering
    \begin{tabular}{@{}lcll@{}}
        \toprule
        Component & Number & Functional form & Data specification \\
        \midrule
        Leader objective 
            & $1$ 
            & $f(w)=c^\top w$ 
            & $c\in\mathbb Z^n$ \\
        Follower objective 
            & $1$ 
            & $g(w)=-c^\top w$ 
            & Worst-case objective \\
        Leader constraints 
            & $m_1$ 
            & $p_i(w)=b_{i0}+b_i^\top w$ 
            & $b_{i0}\in\mathbb Z,\ b_i\in\mathbb Z^n$ \\
        Follower constraints 
            & $m_2$ 
            & $p_j(w)=M-w^\top A_jw$ 
            & $A_j\in\mathbb Z^{n\times n},\ A_j\succ0$ \\
        \bottomrule
    \end{tabular}
        \caption{Data specifications for the test instances.}
    \label{tab:instance_design}
\end{table}

This design is in line with the structured linear and quadratic 
testbeds commonly used to evaluate disjunctive-cut methods for integer 
bilevel optimization~\citep{fischettiUseIntersectionCuts2018,
gaarSOCPbasedDisjunctiveCuts2024,horlander2025using,
taninmis2026nonconvex}. As in those studies, we use a controlled 
subclass to examine the computational behavior of the proposed 
separation mechanism. Our instances place the nonlinear component 
in the follower constraints, thereby complementing related experiments 
centered on linear bilevel models or quadratic follower objectives.
In summary, each instance consists of solving the bilevel problem
\begin{align*}
\min_{x,y}\quad & c^\top (x,y) \\
\text{s.t.}\quad
& b_{i0} + b_i^\top (x,y) \geq 0, && i\in I, \\
& y\in\Omega(x), \\
& x\in\mathbb Z^{n_1},
\end{align*}
where
$$ \Omega(x) := \argmin_{z \in \mathbb Z^{n_2}}\left\{ -c^\top(x,z) : (x,z)^\top A_j (x,z) \leq M, \ j \in J \right\}. $$

Recall that the follower objective and constraint polynomials are assumed 
to be integer-preserving, possibly after a positive scaling. Accordingly, 
the coefficients $c$, $b_{i0}$, $b_i$, and $A_j$ are chosen to be integer. 
To generate these coefficients randomly, we fix a parameter 
$M \in \mathbb N$ that controls the resolution of the integer coefficients.

Table~\ref{tab:data_generation} summarizes the distributions and 
generation rules used to construct the instances. Throughout, 
$\mathcal{DU}(a,b)$ denotes the discrete uniform distribution over the 
integers between $a$ and $b$, inclusive, and $\mathcal{U}(a,b)$ denotes 
its continuous counterpart.

\begin{table}[htbp]
    \centering
    \begin{tabular}{@{}lll@{}}
        \toprule
        Component & Distribution or generation rule & Conditions \\
        \midrule
        $c$ 
            & $\mathcal{DU}(-M,M)$ 
            & $c\neq 0$ \\
        $b_i$, $i\in I$ 
            & $\mathcal{DU}(-M,M)$ 
            & $b_i\neq 0$ \\
        $b_{i0}$, $i\in I$ 
            & $\mathcal{DU}(-L_i,L_i)$ 
            & $L_i=\lfloor R_{\min}\|b_i\|_2\rfloor$ \\
        $r_\ell$, $\ell=1,\ldots,n$
            & $\mathcal{U}(R_{\min},R_{\max})$ 
            & Semi-axis lengths \\
        $B$ 
            & $\mathcal{N}(0,1)$ 
            & i.i.d.\ entries \\
        $Q$ 
            & $B=QR$ 
            & $R_{\ell\ell}>0$ \\
        $\Delta$ 
            & $\diag(r_1^{-2},\ldots,r_n^{-2})$ 
            & \\
        $\bar A$ 
            & $Q^\top\Delta Q$ 
            & $\bar A\succ 0$ \\
        $A$ 
            & $\operatorname{round}(M\bar A)$ 
            & Entrywise rounding \\
        \bottomrule
    \end{tabular}
        \caption{Random generation of the instance data.}
    \label{tab:data_generation}
\end{table}

The entries of $c$ and $b_i$, $i\in I$, are sampled independently, 
discarding null vectors. The sampling interval for $b_{i0}$ ensures 
that the boundary hyperplane of every upper-level constraint intersects 
the closed ball of radius $R_{\min}$ centered at the origin, possibly 
tangentially.

The follower constraints are constructed to approximate ellipsoidal 
regions whose semi-axis lengths lie between two prescribed parameters 
$0<R_{\min}\leq R_{\max}$. Specifically, for each $j\in J$, we first 
generate an ellipsoid of the form $w^\top \bar A_j w \leq 1$, 
where $\bar A_j$ is constructed according to the procedure described 
in Table~\ref{tab:data_generation}. The orthogonal factor $Q$ is obtained 
from the unique $QR$ factorization with positive diagonal entries in 
$R$ of a matrix with i.i.d.\ standard normal entries. This procedure 
samples $Q$ uniformly from the orthogonal group 
$\mathcal{O}(n)$~\citep[see][]{gupta2000matrix}.

To obtain integer-preserving constraints, we scale each quadratic 
inequality by $M$ and round the coefficients of $M\bar A_j$ to the 
nearest integer. This yields an integer matrix $A_j$ and a constraint $w^\top A_j w \leq M$, 
which approximates the original ellipsoidal region.

We consider the parameter values summarized in 
Table~\ref{tab:experimental_parameters}. Five independent instances 
are generated for each combination of problem dimensions, numbers 
of constraints, and semi-axis ranges, resulting in a total of 
$5\times 3\times 3\times 5=225$ instances.

\begin{table}[htbp]
    \centering
    \begin{tabular}{@{}lll@{}}
        \toprule
        Parameter & Description & Values \\
        \midrule
        $n_1=n_2$ 
            & Variables per level 
            & $\{2,4,6,8,10\}$ \\
        $m_1=m_2$ 
            & Constraints per level 
            & $\{1,2,3\}$ \\
        $(R_{\min},R_{\max})$ 
            & Semi-axis range 
            & $\{(3,5),(5,10),(10,15)\}$ \\
        $M$ 
            & Integer coefficient resolution 
            & $100$ \\
        \midrule
        & Parameter combinations & $45$ \\
        & Instances per combination & $5$ \\
        & Total number of instances & $225$ \\
        \bottomrule
    \end{tabular}
        \caption{Experimental parameters and instance dimensions.}
    \label{tab:experimental_parameters}
\end{table}
Although each $\bar A_j$ is positive definite by construction, 
entrywise rounding does not necessarily preserve positive definiteness 
or even positive semidefiniteness. A sufficient condition for the 
rounded matrices to remain positive definite is $M > n R_{\max}^2,
$ which can be relaxed to $M > \frac{1}{2}nR_{\max}^2$ 
when rounding to the nearest integer. Over the parameter grid 
considered, these sufficient bounds attain values of $4500$ and 
$2250$, respectively, both substantially larger than the prescribed 
value $M=100$. Hence, positive definiteness cannot be guaranteed 
a priori and must be checked during instance generation.

A singular positive semidefinite matrix defines an unbounded 
individual quadratic region, although the intersection of several 
such regions may still be bounded, whereas an indefinite matrix 
gives rise to a nonconvex quadratic region.

Before rounding, each upper-level linear constraint is individually 
compatible with the follower quadratic constraints, since the 
corresponding halfspace intersects the closed ball of radius 
$R_{\min}$ contained in all the original ellipsoids. However, this 
property need not be preserved after rounding. Moreover, when 
$m_1>1$, the intersection of the upper-level halfspaces may render 
the continuous high-point relaxation infeasible. Instances failing 
the implemented matrix acceptance or feasibility checks are 
discarded and regenerated.

Finally, note that any quadratic module containing a polynomial 
of the form $M-w^\top A w$, with $A\succ 0$, also contains a polynomial 
of the form $R^2-\|w\|_2^2$ for some $R>0$. Consequently, provided that 
the corresponding quadratic module contains at least one such 
polynomial, the Archimedean property is automatically satisfied, 
and no additional redundant ball constraint of the form
$R^2-\|w\|_2^2\geq 0$ is required.

\subsection{Numerical Results}\label{sec:numerical-results}

The implementation described in Section~\ref{sec:implementation} was run on a \emph{2021 iMac} with an \emph{Apple M1} processor. It was applied to every generated instance, single-threaded and with a time limit of 2 hours per instance. The maximum relaxation order was set to $r_{\max}=2$ and the adaptive procedure of Section~\ref{subsec:adaptive-order} was started at $r_0=1$. 

An instance is reported as \emph{solved} if the branch-and-cut search terminated within the time limit, either with an optimal bilevel solution or with a proof of bilevel infeasibility, and as \emph{time limit} (TL) otherwise. Running times, numbers of nodes and numbers of cut-generation attempts (CGs) are aggregated by shifted geometric means~\citep{achterberg2007constraint}, with shifts of 10\,s, 100 nodes and 10 CGs, respectively. The positive shifts accommodate zero-valued observations and reduce the influence of extreme values. Instances reaching the time limit are counted at 7200\,s. The number of CGs counts every time the adaptive cut-generation procedure was invoked, including the times when all disjunctive branches were empty.

\begin{figure}[htbp]
\centering
\begin{tikzpicture}
\begin{semilogxaxis}[width=0.9\textwidth,height=0.5\textwidth,xmin=0.001,xmax=7200,ymin=0,ymax=45,
  xlabel={Time (s)},ylabel={Instances solved},ytick={0,5,...,45},grid=major,
  legend pos=north west,legend cell align=left]
\addplot[const plot,thick,color=blue] coordinates {(0.001,0) (0.02415,1) (0.02854,2) (0.1092,3) (0.1162,4) (0.1547,5) (0.1735,6) (0.1871,7) (0.1929,8) (0.2416,9) (0.2603,10) (0.3945,11) (0.4117,12) (0.4316,13) (0.4755,14) (0.5005,15) (0.5211,16) (0.5524,17) (0.6357,18) (0.6781,19) (0.8739,20) (1.11,21) (1.182,22) (1.203,23) (1.518,24) (1.738,25) (2.108,26) (2.187,27) (2.229,28) (2.312,29) (2.467,30) (2.586,31) (3.849,32) (3.95,33) (4.283,34) (4.36,35) (5.762,36) (7.927,37) (8.112,38) (8.897,39) (9.833,40) (10.08,41) (10.13,42) (10.29,43) (17.17,44) (40.99,45) (7200,45)};
\addlegendentry{$n_1=n_2=2$ (45/45)}
\addplot[const plot,thick,color=red] coordinates {(0.001,0) (1.325,1) (1.49,2) (2.835,3) (4.744,4) (15.21,5) (20.99,6) (22.62,7) (29.07,8) (35.48,9) (43.01,10) (56.36,11) (56.64,12) (58.04,13) (60.21,14) (60.29,15) (80.55,16) (97.86,17) (102.8,18) (116.4,19) (119.6,20) (135.3,21) (152.8,22) (229.1,23) (229.1,24) (236.5,25) (279.2,26) (350.7,27) (357,28) (506.3,29) (558.9,30) (567.9,31) (3657,32) (3867,33) (5927,34) (7200,34)};
\addlegendentry{$n_1=n_2=4$ (34/45)}
\addplot[const plot,thick,color=green!60!black] coordinates {(0.001,0) (9.553,1) (25.19,2) (195.4,3) (321,4) (873.3,5) (1722,6) (2019,7) (2139,8) (2370,9) (2492,10) (2904,11) (3317,12) (3715,13) (4089,14) (7200,14)};
\addlegendentry{$n_1=n_2=6$ (14/45)}
\addplot[const plot,thick,color=orange] coordinates {(0.001,0) (108.9,1) (824.7,2) (2840,3) (7200,3)};
\addlegendentry{$n_1=n_2=8$ (3/45)}
\addplot[const plot,thick,color=violet] coordinates {(0.001,0) (5422,1) (7200,1)};
\addlegendentry{$n_1=n_2=10$ (1/45)}
\end{semilogxaxis}
\end{tikzpicture}
\caption{Cumulative number of solved instances as a function of running time, by number of variables. Each group contains 45 instances.}
\label{fig:results-cumulative}
\end{figure}
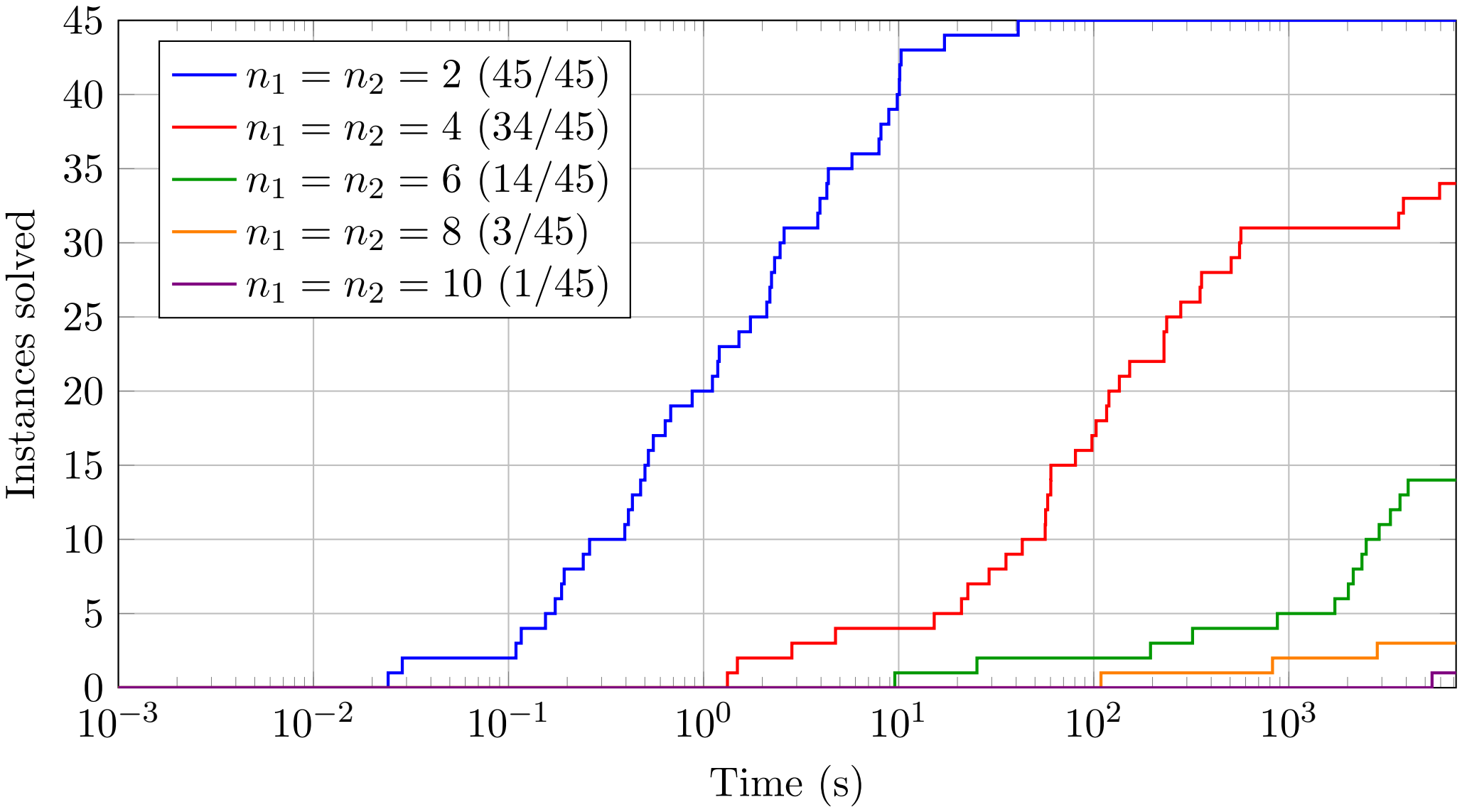

Table~\ref{tab:results-nm} reports the results grouped by the number of variables and constraints, and Table~\ref{tab:results-nr} by the number of variables and the semi-axis pair used to generate the follower ellipsoids. Of the 225 instances, 97 were solved and 128 reached the time limit. The 97 solved instances comprise 78 instances solved to optimality and 19 instances proved bilevel infeasible. The number of solved instances is 45, 34, 14, 3, 1 for $n_1=n_2=2,4,6,8,10$, respectively, and the longest running time among solved instances is 5927.5\,s. Figure~\ref{fig:results-cumulative} shows the cumulative number of solved instances as a function of running time for each number of variables.

The results identify dimension as the parameter that has had the biggest effect on the implementation's performance. All instances with $n_1=n_2=2$ are solved, whereas only one with $n_1=n_2=10$ is solved within the time limit. Increasing the number of constraints often reduces the observed effort, which is consistent with tighter feasible regions, although the experiment was not designed to establish a causal effect. The semi-axis results do show the expected behavior as instances with larger semi-axes and bigger feasible regions have required more effort to solve. Since no competing method covers exactly the same polynomial setting, these experiments are intended to assess the behavior and limitations of the proposed implementation rather than to claim computational superiority.

\begin{table}[htbp]
\centering
\caption{Results by number of variables and constraints (five instances per semi-axis pair). Solved: optimality or bilevel infeasibility proved; TL: time limit reached; CGs: cut-generation attempts. All instances included. Shifts: 10\,s (time), 100 (nodes), 10 (CGs). Solve times are averaged both over all instances and over solved instances only.}
\label{tab:results-nm}
\small
\begin{tabular}{@{}rr rrr >{\raggedleft\arraybackslash}p{0.1\linewidth}>{\raggedleft\arraybackslash}p{0.1\linewidth}rr@{}}
\toprule
& & \multicolumn{3}{c}{Instances} & \multicolumn{4}{c}{Shifted geometric mean} \\
\cmidrule(lr){3-5}\cmidrule(l){6-9}
$n_1=n_2$ & $m_1=m_2$ & Total & Solved & TL & \multicolumn{2}{c}{Time (s) (all, solved)} &  Nodes & CGs \\
\midrule
2 & 1 & 15 & 15 & 0 & 2.6 & 2.6 & 706 & 154 \\
 & 2 & 15 & 15 & 0 & 3.5 & 3.5 & 440 & 77 \\
 & 3 & 15 & 15 & 0 & 2.8 & 2.8 & 311 & 54 \\
\cmidrule(l){2-9}
 & All & 45 & 45 & 0 & 2.9 & 2.9 & 463 & 87 \\
\midrule
4 & 1 & 15 & 10 & 5 & 521.6 & 134.4 & 112018 & 19387 \\
 & 2 & 15 & 11 & 4 & 466.5 & 167.7 & 65651 & 9596 \\
 & 3 & 15 & 13 & 2 & 144.8 & 75.5 & 14129 & 1394 \\
\cmidrule(l){2-9}
 & All & 45 & 34 & 11 & 329.7 & 116.4 & 47061 & 6385 \\
\midrule
6 & 1 & 15 & 5 & 10 & 4228.6 & 1454.8 & 711260 & 99146 \\
 & 2 & 15 & 4 & 11 & 3927.2 & 735.8 & 378533 & 37020 \\
 & 3 & 15 & 5 & 10 & 3250.4 & 656.7 & 226211 & 19318 \\
\cmidrule(l){2-9}
 & All & 45 & 14 & 31 & 3779.3 & 901.9 & 393455 & 41392 \\
\midrule
8 & 1 & 15 & 1 & 14 & 6767.4 & 2839.8 & 436553 & 45556 \\
 & 2 & 15 & 1 & 14 & 6234.6 & 824.7 & 266964 & 17951 \\
 & 3 & 15 & 1 & 14 & 5474.0 & 108.9 & 156981 & 8997 \\
\cmidrule(l){2-9}
 & All & 45 & 3 & 42 & 6135.5 & 646.5 & 263508 & 19452 \\
\midrule
10 & 1 & 15 & 0 & 15 & 7200.0 & -- & 113307 & 8043 \\
 & 2 & 15 & 0 & 15 & 7200.0 & -- & 48280 & 2567 \\
 & 3 & 15 & 1 & 14 & 7065.2 & 5422.4 & 62500 & 2025 \\
\cmidrule(l){2-9}
 & All & 45 & 1 & 44 & 7154.8 & 5422.4 & 69931 & 3472 \\
\midrule
\multicolumn{2}{@{}l}{All instances} & 225 & 97 & 128 & 930.0 & 53.9 & 45307 & 4438 \\
\bottomrule
\end{tabular}
\end{table}

\begin{table}[htbp]
\centering
\caption{Results by number of variables and ellipsoid semi-axes (five instances per number of constraints). All instances included. Columns as in Table~\ref{tab:results-nm}.}
\label{tab:results-nr}
\small
\begin{tabular}{@{}rr rrr >{\raggedleft\arraybackslash}p{0.08\linewidth}>{\raggedleft\arraybackslash}p{0.08\linewidth}rr@{}}
\toprule
& & \multicolumn{3}{c}{Instances} & \multicolumn{4}{c}{Shifted geometric mean} \\
\cmidrule(lr){3-5}\cmidrule(l){6-9}
$n_1=n_2$ & $(R_{\min},R_{\max})$ & Total & Solved & TL & \multicolumn{2}{c}{Time (s) (all, solved)} & Nodes & CGs \\
\midrule
2 & $(3,5)$ & 15 & 15 & 0 & 0.7 & 0.7 & 147 & 23 \\
 & $(5,10)$ & 15 & 15 & 0 & 2.8 & 2.8 & 582 & 118 \\
 & $(10,15)$ & 15 & 15 & 0 & 5.9 & 5.9 & 959 & 208 \\
\cmidrule(l){2-9}
 & All & 45 & 45 & 0 & 2.9 & 2.9 & 463 & 87 \\
\midrule
4 & $(3,5)$ & 15 & 15 & 0 & 38.6 & 38.6 & 4917 & 466 \\
 & $(5,10)$ & 15 & 12 & 3 & 324.9 & 145.5 & 53287 & 6900 \\
 & $(10,15)$ & 15 & 7 & 8 & 2395.9 & 676.3 & 391489 & 79528 \\
\cmidrule(l){2-9}
 & All & 45 & 34 & 11 & 329.7 & 116.4 & 47061 & 6385 \\
\midrule
6 & $(3,5)$ & 15 & 13 & 2 & 1083.8 & 808.4 & 88911 & 5637 \\
 & $(5,10)$ & 15 & 1 & 14 & 6889.4 & 3714.8 & 813786 & 101352 \\
 & $(10,15)$ & 15 & 0 & 15 & 7200.0 & -- & 841306 & 123974 \\
\cmidrule(l){2-9}
 & All & 45 & 14 & 31 & 3779.3 & 901.9 & 393455 & 41392 \\
\midrule
8 & $(3,5)$ & 15 & 3 & 12 & 4454.7 & 646.5 & 138448 & 6169 \\
 & $(5,10)$ & 15 & 0 & 15 & 7200.0 & -- & 333824 & 30996 \\
 & $(10,15)$ & 15 & 0 & 15 & 7200.0 & -- & 395837 & 38466 \\
\cmidrule(l){2-9}
 & All & 45 & 3 & 42 & 6135.5 & 646.5 & 263508 & 19452 \\
\midrule
10 & $(3,5)$ & 15 & 1 & 14 & 7065.2 & 5422.4 & 50196 & 1292 \\
 & $(5,10)$ & 15 & 0 & 15 & 7200.0 & -- & 102512 & 5230 \\
 & $(10,15)$ & 15 & 0 & 15 & 7200.0 & -- & 66450 & 6179 \\
\cmidrule(l){2-9}
 & All & 45 & 1 & 44 & 7154.8 & 5422.4 & 69931 & 3472 \\
\midrule
\multicolumn{2}{@{}l}{All instances} & 225 & 97 & 128 & 930.0 & 53.9 & 45307 & 4438 \\
\bottomrule
\end{tabular}
\end{table}

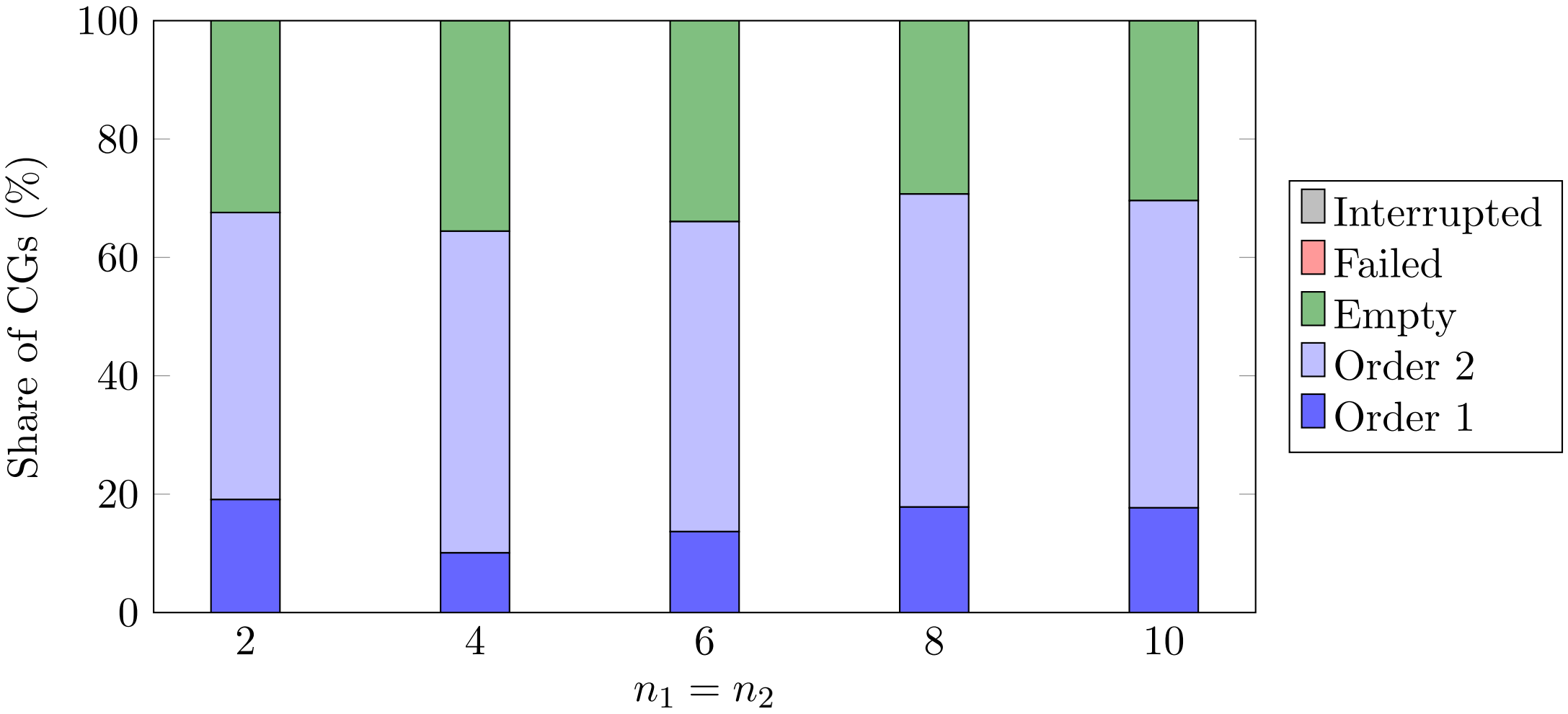
\begin{figure}[h!]
\centering
\begin{tikzpicture}
\begin{axis}[ybar stacked,bar width=18pt,width=0.75\textwidth,height=0.45\textwidth,ymin=0,ymax=100,
  xlabel={$n_1=n_2$},ylabel={Share of CGs (\%)},symbolic x coords={2,4,6,8,10},xtick=data,
  legend style={at={(1.03,0.5)},anchor=west},legend cell align=left,reverse legend]
\addplot[fill=blue!60,draw=black] coordinates {(2,19.09) (4,10.08) (6,13.67) (8,17.82) (10,17.69)};
\addlegendentry{Order 1}
\addplot[fill=blue!25,draw=black] coordinates {(2,48.49) (4,54.35) (6,52.38) (8,52.89) (10,51.91)};
\addlegendentry{Order 2}
\addplot[fill=green!50!black!50,draw=black] coordinates {(2,32.42) (4,35.55) (6,33.94) (8,29.28) (10,30.38)};
\addlegendentry{Empty}
\addplot[fill=red!40,draw=black] coordinates {(2,0.00) (4,0.01) (6,0.00) (8,0.00) (10,0.02)};
\addlegendentry{Failed}
\addplot[fill=gray!50,draw=black] coordinates {(2,0.00) (4,0.00) (6,0.00) (8,0.00) (10,0.01)};
\addlegendentry{Interrupted}
\end{axis}
\end{tikzpicture}
\caption{Distribution of cut-generating problem outcomes by number of variables (data of Table~\ref{tab:results-cgp}). Failed and interrupted CGs together account for at most 0.03\% in every group and are not visible at this scale.}
\label{fig:results-cgp}
\end{figure}

Table~\ref{tab:results-cgp} and Figure~\ref{fig:results-cgp} report the 
outcomes of the 9,655,764 CGs attempted over all instances. A separating 
cut was obtained at order $r=1$ in 13.0\% of them and at order $r=2$ 
in 53.2\%. In 33.8\% of the CGs, all disjunctive branches were empty 
and the corresponding node was fathomed. Of the remaining CGs, 
52 were interrupted by the time limit and 462 failed due to numerical 
issues encountered by MOSEK. In the latter case, no separating cut 
was generated, and the algorithm proceeded without adding a cut.

\begin{table}[h!]
\centering
\small
\begin{tabular}{@{}r r rr rr rr r r@{}}
\toprule
& & \multicolumn{2}{c}{Order 1} & \multicolumn{2}{c}{Order 2} & \multicolumn{2}{c}{Empty} & Failed & Interr. \\
\cmidrule(lr){3-4}\cmidrule(lr){5-6}\cmidrule(lr){7-8}\cmidrule(lr){9-9}\cmidrule(l){10-10}
$n_1=n_2$ & CGs & \# & \% & \# & \% & \# & \% & \# & \# \\
\midrule
2 & 10\,737 & 2\,050 & 19.1 & 5\,206 & 48.5 & 3\,481 & 32.4 & 0 & 0 \\
4 & 3\,665\,875 & 369\,694 & 10.1 & 1\,992\,585 & 54.4 & 1\,303\,297 & 35.6 & 296 & 3 \\
6 & 4\,306\,497 & 588\,747 & 13.7 & 2\,255\,944 & 52.4 & 1\,461\,721 & 33.9 & 70 & 15 \\
8 & 1\,410\,028 & 251\,321 & 17.8 & 745\,832 & 52.9 & 412\,811 & 29.3 & 49 & 15 \\
10 & 262\,627 & 46\,448 & 17.7 & 136\,318 & 51.9 & 79\,795 & 30.4 & 47 & 19 \\
\midrule
All & 9\,655\,764 & 1\,258\,260 & 13.0 & 5\,135\,885 & 53.2 & 3\,261\,105 & 33.8 & 462 & 52 \\
\bottomrule
\end{tabular}
\caption{Outcomes of the cut-generating problems, summed over all instances with the same number of variables. Order~1/Order~2: separating cut obtained at relaxation order $r=1$/$r=2$; Empty: all branches empty, node fathomed; Failed: no separating cut found up to order $r_{\max}=2$ and branches not proved empty, node fathomed; Interr.: cut-generating problem stopped by the time limit. Percentages refer to the total number of CGs.}
\label{tab:results-cgp}
\end{table}

\section{Conclusions}\label{sec:conclusions}

This paper develops a disjunctive-cut framework for all-integer bilevel optimization with polynomial objectives and constraints. An improving follower solution and the discrete margin implied by integer-valued polynomial data produce an open bilevel-free region whose complement is a finite union of closed semialgebraic branches. The central methodological contribution is to convexify these generally nonconvex branches through a moment--SOS hierarchy and to seek a common separating affine inequality in a single semidefinite optimization problem. Under compactness and Archimedean assumptions, the hierarchy converges to the exact disjunctive hull, and every point outside this hull admits a separating certificate at a finite relaxation order.

The framework fills a gap between existing bilevel disjunctive-cut methods and general polynomial follower structure. Previous approaches derive linear or second-order-cone cut-generating problems for linear, conic, or quadratic subclasses, or decompose a nonlinear cut-generating problem into branchwise integer nonlinear subproblems. Here, polynomial objectives and constraints may occur at both levels, and the follower can be nonconvex beyond an indefinite quadratic objective. When a branch retains an exact conic representation, its SOS certificate can be replaced by a conic Farkas certificate, yielding a hybrid formulation that concentrates semidefinite effort on the branches that require it.

The computational study tests the proposed branch-and-cut implementation on 225 quadratically constrained instances. Within the two-hour limit, 77 instances are solved, including 54 solved to optimality and 23 proved bilevel infeasible. The method solves all 45 instances with $n_1=n_2=2$, but only 34, 14, 3, and 1 instances when the common dimension increases to 4, 6, 8, and 10, respectively. Across 9,655,764 cut-generating problems, 13.0\% yield a separating cut at order one, 53.2\% at order two, and 33.8\% identify an empty disjunctive union and fathom the node. Thus, low-order certificates are sufficient in almost all completed separation calls, while the overall results also show that the size of the semidefinite models and the branch-and-cut tree rapidly limit scalability.

Several limitations remain. Finite-order existence does not provide a practical a priori bound on the required relaxation order, and moment and localizing matrices grow rapidly with the number of variables, polynomial degree, and order. The experiments cover a convex-quadratic follower-constraint subclass with linear objectives and leader constraints, rather than the full polynomial class allowed by the theory. The exactness of the complete branch-and-cut method also depends on specifying a globally valid node relaxation, an exact follower oracle, numerical tolerances, and a finite-convergence fallback when the prescribed maximum order does not separate the candidate. Finally, although polynomials are dense in the continuous functions on compact domains and can approximate nonlinear data very accurately, exact guarantees for a nonpolynomial bilevel model require explicit control of approximation errors in follower feasibility and optimality.

Future work should investigate sparse and structured moment relaxations, branch-dependent orders, certificate reuse, numerical scaling, and stronger conic or quadratic descriptions of selected branches. Other relevant directions include principled stopping and fallback rules, separation at fractional leader decisions, and approximation guarantees for continuous nonpolynomial data. Computational work on genuinely higher-degree and nonconvex polynomial followers will be essential for determining the range in which the additional modeling generality compensates for the cost of semidefinite separation.

\section*{Acknowledgements}

The authors acknowledge financial support by grants PID2022-139219OB-I00, PID2024-156594NB-C21, and 
RED2022-134149-T (Thematic Network on Location Science and Related Problems), funded by MICIU/AEI/10.13039/501100011033. Additional support was provided by the FEDER+Junta de Andalucía projects C‐EXP‐139‐UGR23 and AT 21\_00032, and by projects SOL2024-31596
and SOL2024-31708 funded by US. The authors also acknowledge the IMAG-Maria de Maeztu grant CEX2020-001105-M / AEI / 10.13039 / 501100011033 and the IMUS--Maria de Maeztu grant CEX2024-001517-M.

\bibliographystyle{plainnat}
\bibliography{refs}

@book{Ben-Tal2001-ey,
  title     = {Lectures on Modern Convex Optimization:
               Analysis, Algorithms, and Engineering Applications},
  author    = {Ben-Tal, Aharon and Nemirovski, Arkadi},
  publisher = {Society for Industrial and Applied Mathematics},
  series    = {MPS-SIAM Series on Optimization},
  volume    = {2},
  year      = {2001},
  address   = {Philadelphia, PA},
}

@book{bard2013practical,
  author    = {Bard, Jonathan F.},
  title     = {Practical Bilevel Optimization:
               Algorithms and Applications},
  series    = {Nonconvex Optimization and Its Applications},
  volume    = {30},
  year      = {1998},
  publisher = {Kluwer Academic Publishers},
  address   = {Dordrecht, The Netherlands},
  doi       = {10.1007/978-1-4757-2836-1}
}

@article{colson2007overview,
  title = {An Overview of Bilevel Optimization},
  author = {Colson, Beno{\^\i}t and Marcotte, Patrice and Savard, Gilles},
  year = {2007},
  journal = {Annals of Operations Research},
  volume = {153},
  number = {1},
  pages = {235--256}
}

@book{dempe2020bilevel,
  title = {Bilevel Optimization: Advances and Next Challenges},
  author = {Dempe, Stephan and Zemkoho, Alain B.},
  year = {2020},
  series = {Springer Optimization and Its Applications},
  volume = {161},
  publisher = {Springer},
  address = {Cham}
}

@article{kleinert2021survey,
  title = {A Survey on Mixed-Integer Programming Techniques in Bilevel Optimization},
  author = {Kleinert, Thomas and Labb{\'e}, Martine and Ljubi{\'c}, Ivana and Schmidt, Martin},
  year = {2021},
  journal = {EURO Journal on Computational Optimization},
  volume = {9},
  pages = {100007},
}

@inproceedings{bennett2008bilevel,
  author    = {Bennett, Kristin P. and Kunapuli, Gautam
               and Hu, Jing and Pang, Jong-Shi},
  title     = {Bilevel Optimization and Machine Learning},
  booktitle = {Computational Intelligence: Research Frontiers},
  series    = {Lecture Notes in Computer Science},
  volume    = {5050},
  year      = {2008},
  pages     = {25--47},
  publisher = {Springer},
  address   = {Berlin, Heidelberg},
  doi       = {10.1007/978-3-540-68860-0_2}
}

@article{edmunds1992algorithm,
  title = {An Algorithm for the Mixed-Integer Nonlinear Bilevel Programming Problem},
  author = {Edmunds, Thomas A. and Bard, Jonathan F.},
  year = {1992},
  journal = {Annals of Operations Research},
  volume = {34},
  number = {1},
  pages = {149--162},
}

@article{jan1994nonlinear,
  title = {Nonlinear Integer Bilevel Programming},
  author = {Jan, Rong-Hong and Chern, Maw-Sheng},
  year = {1994},
  journal = {European Journal of Operational Research},
  volume = {72},
  number = {3},
  pages = {574--587},
}

@article{gumucs2005global,
  title = {Global Optimization of Mixed-Integer Bilevel Programming Problems},
  author = {G{\"u}m{\"u}{\c s}, Zeynep H. and Floudas, Christodoulos A.},
  year = {2005},
  journal = {Computational Management Science},
  volume = {2},
  number = {3},
  pages = {181--212},
}

@article{mitsos2010global,
  title = {Global Solution of Nonlinear Mixed-Integer Bilevel Programs},
  author = {Mitsos, Alexander},
  year = {2010},
  journal = {Journal of Global Optimization},
  volume = {47},
  number = {4},
  pages = {557--582},
}

@article{kleinert2021outer,
  title = {Outer Approximation for Global Optimization of Mixed-Integer Quadratic Bilevel Problems},
  author = {Kleinert, Thomas and Grimm, Veronika and Schmidt, Martin},
  year = {2021},
  journal = {Mathematical Programming},
  volume = {188},
  number = {2},
  pages = {461--521},
}

@article{horlander2022penalty,
  title = {A Penalty Branch-and-Bound Method for Mixed-Integer Quadratic Bilevel Problems},
  author = {Horl{\"a}nder, Andreas and Schmidt, Martin},
  year = {2022}
}

@inproceedings{horlander2023penalty,
  title = {A Penalty Branch-and-Bound Method for Mixed-Integer Quadratic Bilevel Problems. Part II: Penalty Updates},
  booktitle = {Operations Research Proceedings 2022: Selected Papers of the Annual International Conference of the German Operations Research Society (GOR), Karlsruhe, Germany, September 6--9, 2022},
  author = {Horl{\"a}nder, Andreas and Schmidt, Martin},
  year = {2023},
  pages = {147--153},
  publisher = {Springer Nature},
  address = {}
}

@article{bomze2025mixed,
  title = {Mixed-Integer Bilevel Optimization with Nonconvex Quadratic Lower-Level Problems: Complexity and a Solution Method},
  author = {Bomze, Immanuel and Horl{\"a}nder, Andreas and Schmidt, Martin},
  year = {2025},
  journal = {Journal of Global Optimization},
  volume = {93},
  number = {1},
  pages = {1--25},
}

@article{audet2007disjunctive,
  title = {Disjunctive Cuts for Continuous Linear Bilevel Programming},
  author = {Audet, Charles and Haddad, Jean and Savard, Gilles},
  year = {2007},
  journal = {Optimization Letters},
  volume = {1},
  number = {3},
  pages = {259--267},
}

@article{fischettiUseIntersectionCuts2018,
  title = {On the Use of Intersection Cuts for Bilevel Optimization},
  author = {Fischetti, Matteo and Ljubi{\'c}, Ivana and Monaci, Michele and Sinnl, Markus},
  year = {2018},
  month = nov,
  journal = {Mathematical Programming},
  volume = {172},
  number = {1},
  pages = {77--103},
  langid = {english}
}

@article{gaarSOCPbasedDisjunctiveCuts2024,
  title = {On SOCP-Based Disjunctive Cuts for Solving a Class of Integer Bilevel Nonlinear Programs},
  author = {Gaar, Elisabeth and Lee, Jon and Ljubi{\'c}, Ivana and Sinnl, Markus and Tan{\i}nm{\i}{\c s}, K{\"u}bra},
  year = {2024},
  month = jul,
  journal = {Mathematical Programming},
  volume = {206},
  number = {1--2},
  pages = {91--124},
  langid = {english}
}

@article{horlander2025using,
  title = {Using Disjunctive Cuts in a Branch-and-Cut Method to Solve Convex Integer Nonlinear Bilevel Problems},
  author = {Horl{\"a}nder, Andreas and Ljubi{\'c}, Ivana and Schmidt, Martin},
  year = {2025}
}

@article{taninmis2026nonconvex,
  title = {On Solving Integer Bilevel Optimization Problems with a Non-Convex Quadratic Follower Objective Function Using Disjunctive Cuts},
  author = {Tan{\i}nm{\i}{\c s}, K{\"u}bra and Gaar, Elisabeth and Lee, Jon and Ljubi{\'c}, Ivana and Sinnl, Markus},
  year = {2026},
  journal = {arXiv preprint},
  eprint = {2610.01197},
  archivePrefix = {arXiv}
}

@article{judice2006complementarity,
  title = {A Complementarity-Based Partitioning and Disjunctive Cut Algorithm for Mathematical Programming Problems with Equilibrium Constraints},
  author = {J{\'u}dice, Joaquim J. and Sherali, Hanif D. and Ribeiro, Isabel M. and Faustino, Ana M.},
  year = {2006},
  journal = {Journal of Global Optimization},
  volume = {36},
  number = {1},
  pages = {89--114},
}

@article{towle2020intersection,
  title = {Intersection Disjunctions for Reverse Convex Sets},
  author = {Towle, Eli and Luedtke, James},
  year = {2020},
  journal = {Mathematical Programming},
  volume = {183},
  pages = {199--232}
}

@article{lodi2023disjunctive,
  title = {Disjunctive Cuts in Mixed-Integer Conic Optimization},
  author = {Lodi, Andrea and Tanneau, Mathieu and Vielma, Juan Pablo},
  year = {2023},
  journal = {Mathematical Programming},
  volume = {199},
  pages = {671--719},
}

@article{fang2026disjunctive,
  title = {Disjunctive Benders Decomposition},
  author = {Fang, Kaiwen and Sin, Inho and Byeon, Geunyeong},
  year = {2026},
  journal = {arXiv preprint},
  eprint = {2506.03561},
  archivePrefix = {arXiv},
}

@article{modaresiIntersectionCutsNonlinear2016,
  title = {Intersection Cuts for Nonlinear Integer Programming: Convexification Techniques for Structured Sets},
  shorttitle = {Intersection Cuts for Nonlinear Integer Programming},
  author = {Modaresi, Sina and K{\i}l{\i}n{\c c}, Mustafa R. and Vielma, Juan Pablo},
  year = {2016},
  month = jan,
  journal = {Mathematical Programming},
  volume = {155},
  number = {1--2},
  pages = {575--611},
  langid = {english}
}

@article{burerHowConvexifyIntersection2017,
  title = {How to Convexify the Intersection of a Second-Order Cone and a Nonconvex Quadratic},
  author = {Burer, Samuel and {K{\i}l{\i}n{\c c}-Karzan}, Fatma},
  year = {2017},
  month = mar,
  journal = {Mathematical Programming},
  volume = {162},
  number = {1--2},
  pages = {393--429},
  langid = {english}
}

@article{putinar1993positive,
  title={Positive polynomials on compact semi-algebraic sets},
  author={Putinar, Mihai},
  journal={Indiana University Mathematics Journal},
  volume={42},
  number={3},
  pages={969--984},
  year={1993},
  publisher={JSTOR}
}

@article{lasserre2001global,
  title={Global optimization with polynomials and the problem of moments},
  author={Lasserre, Jean B},
  journal={SIAM Journal on optimization},
  volume={11},
  number={3},
  pages={796--817},
  year={2001},
  publisher={SIAM}
}

@phdthesis{achterberg2007constraint,
  title = {Constraint Integer Programming},
  author = {Achterberg, Tobias},
  school = {Technische Universit\"at Berlin},
  year = {2007}
}

@book{gupta2000matrix,
  author    = {Gupta, A. K. and A K Gupta and D K Nagar},
  title     = {Matrix variate distributions},
  year      = {2000},
  publisher = {Chapman \& Hall},
  address   = {Boca Raton, FL},
  isbn      = {9781584880462}
}

\end{document}